\pdfoutput=1
\documentclass[preprint,10pt,authoryear]{elsarticle}

\usepackage{graphicx}
\usepackage{array}
\usepackage{tabularx}
\usepackage{booktabs,multirow,makecell}
\usepackage{caption,subcaption}
\usepackage{rotating}

\usepackage{amssymb}
\usepackage{geometry,xcolor,nccmath}
\usepackage{mathtools}

\usepackage{amsmath,amsthm,enumitem}

\usepackage[ruled,vlined]{algorithm2e}

\usepackage{tikz}
\usepackage{pgfplots}
\pgfplotsset{compat=1.18}
\usetikzlibrary{shapes.geometric,arrows.meta,positioning,fit,calc}

\usepackage{lineno}      
\usepackage{moreverb,url}

\usepackage[colorlinks=true,bookmarksopen=true,bookmarksnumbered=true,%
            citecolor=blue,linkcolor=blue,urlcolor=blue]{hyperref}
\usepackage[nameinlink,capitalise]{cleveref}

\crefname{table}{Table}{Tables}
\Crefname{table}{Table}{Tables}
\crefname{figure}{Figure}{Figures}
\Crefname{figure}{Figure}{Figures}
\crefname{algorithm}{Algorithm}{Algorithms}
\Crefname{algorithm}{Algorithm}{Algorithms}
\crefname{algocf}{Algorithm}{Algorithms}
\Crefname{algocf}{Algorithm}{Algorithms}

\newtheorem{proposition}{Proposition}

\crefname{proposition}{Proposition}{Propositions}
\Crefname{proposition}{Proposition}{Propositions}
\crefformat{prop}{#2Proposition~\textup{#1}#3}
\Crefformat{prop}{#2Proposition~\textup{#1}#3}
\crefmultiformat{prop}{#2Propositions~\textup{#1}#3}{ and~#2\textup{#1}#3}{, #2\textup{#1}#3}{, and~#2\textup{#1}#3}
\Crefmultiformat{prop}{#2Propositions~\textup{#1}#3}{ and~#2\textup{#1}#3}{, #2\textup{#1}#3}{, and~#2\textup{#1}#3}
\renewenvironment{proof}[1][\proofname]{{\bfseries #1.}\enskip}{\qed}

\newcommand{\orcid}[1]{\texorpdfstring{\kern.08em\href{https://orcid.org/#1}{%
  \includegraphics[keepaspectratio,width=0.7em]{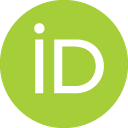}}}{}}

\makeatletter
\def\ps@pprintTitle{%
  \let\@oddhead\@empty\let\@evenhead\@empty
  \def\@oddfoot{\reset@font\hfil\thepage\hfil}%
  \let\@evenfoot\@oddfoot}
\makeatother

\begin{document}

\begin{frontmatter}

\title{A Staged Framework for National-Scale Supplier Selection in Freight Agent-Based Models}

\author[anl]{Abdelrahman Ismael\orcid{0000-0003-0371-2110}\corref{cor1}}
\cortext[cor1]{Corresponding author}
\ead{aismael@anl.gov}

\author[tamu,anl]{Taner Cokyasar\orcid{0000-0001-9687-6725}}
\ead{tcokyasar@tamu.edu}

\author[anl]{Yantao Huang\orcid{0000-0001-9218-0122}}
\ead{yantao.huang@anl.gov}

\address[anl]{Transportation and Power Systems Division, Argonne National Laboratory, 9700 S. Cass Ave, Lemont, IL, 60439, USA}
\address[tamu]{Department of Engineering Technology and Industrial Distribution, Texas A\&M University, Fermier Hall, 106 Ross St., College Station, TX, 77843, USA}

\begin{abstract}
Freight agent-based models need establishment-level supplier--receiver relationships, but firm-to-firm shipment data are unavailable at national scale and a unified optimization is computationally intensive. This paper develops a five-stage framework that converts aggregate freight controls into an establishment-level trade network for United States domestic trade. The framework reproduces Freight Analysis Framework county origin--destination commodity flows and fits the Commodity Flow Survey shipping-distance distribution as an objective, assigns the pairs of producer and consumer North American Industry Classification System sectors through linked linear programming models, allocates commodity capacity to establishments while enforcing establishment capacity as a hard upper bound, partitions establishments among plausible lanes with a distance-decay sampler, and constructs final trade pairs using direct allocation or a soft-constrained linear program. Sensitivity and seed variation show highly stable aggregate outcomes. A nearshoring case study reallocates 5\%, 10\%, and 20\% of Southern California manufacturing production (as a proxy for import pattern changes) to Texas by solving per commodity and supplier NAICS subset linear programs. Effects are heterogeneous by commodity: electronics ton-miles fall monotonically because California production already served a diffused national customer base for which Texas is often closer, while metals and machinery ton-miles rise because California production served a heavily local Los Angeles-basin supply chain and the shift breaks that proximity. The framework provides a scalable, reproducible procedure for going from national commodity-flow controls to synthetic establishment flows for freight simulation and sourcing-scenario analysis.
\end{abstract}


\end{frontmatter}

\section{Introduction}\label{sec:intro}

Supply chains link producers and consumers through the movement of raw materials, intermediate inputs, and finished goods. In 2023, more than 20 billion tons of freight, worth over \$18 trillion, moved through the U.S. transportation system~\citep{bts2024}. Manufacturing alone contributes nearly \$3 trillion in annual value added and roughly one-tenth of U.S. GDP~\citep{bea_gdp_by_industry_2024}. Transportation-related activity, covering freight and passenger movement by both for-hire carriers and the in-house transportation performed by non-transportation establishments, accounted for roughly \$1.33 trillion, or about 4.7\%, of U.S. GDP in 2023 \citep{BTS2024b}. Freight activity supports domestic production but is also a major source of congestion, energy use, and infrastructure wear~\citep{HOLGUIN2018,Winebrake01082008}. Transportation planning would therefore benefit from models that describe the trading relationships between establishments generating the shipments in the first place.

For domestic freight planning, the spatial organization of supply chains matters because two counties with the same aggregate flow can produce very different transportation outcomes depending on which establishments are actually connected. A county may host many establishments in the same industry, but those firms differ in size, in how much they consume, and in the number of trading partners they can plausibly support. Aggregate origin-destination (OD) matrices cannot capture these distinctions. Which establishments are connected also governs supply-chain resilience, since firm-level disruptions cascade through buyer-supplier links, especially when inputs are specialized and hard to replace~\citep{barrot_sauvagnat_2016,carvalho_etal_2021}. Freight demand arises when a receiver needs a commodity and a supplier is chosen to provide it, so supplier selection ties supply-chain structure to flows materializing on transportation networks, including shipments' origins, trip lengths, and sourcing diversity.

Recent events have made the value of modeling supplier selection more visible. Pandemic-era port congestion, the 2021 Suez Canal blockage that stalled several hundred vessels and hundreds of millions of dollars of cargo per hour~\citep{larocco_2021,tran_2024}, hurricane-driven disruptions of Gulf-coast petrochemical and rail corridors such as Hurricane Harvey in 2017, which forced widespread refinery, pipeline, and port shutdowns~\citep{eia_harvey_2017}, and disruptions at global shipping choke points such as the Strait of Hormuz, through which roughly a fifth of world oil consumption transits~\citep{unctad_hormuz_2026} have all shown that shocks to specific facilities or corridors propagate through the freight system in ways that aggregate origin-destination (OD) matrices cannot represent. Trade-pattern shifts are just as important. For example, in 2023 Mexico overtook China as the largest U.S. trading partner~\citep{swanson_romero_2024}. This shift does not only change the origins, but also the mode used where roughly 40\% of Chinese imports arrive through the Ports of Los Angeles and Long Beach, whereas the great majority of Mexican imports cross by truck and rail through Texas~\citep{bts_2017}, which might require a long term relocation of some businesses, redistributing the domestic truck-miles and reshaping sourcing and transportation demand. A zonal model can indicate that inbound tonnage on some corridors has grown while others have shrunk, but it cannot say which domestic establishments now serve which markets, which corridors are structurally exposed, or where the freight consequences of a shift will be felt inside the country. Each of these questions asks about the response of the freight system to a change in the trade partnerships of individual businesses rather than a change in aggregate zonal tonnage, and answering them requires an establishment-level representation of the domestic supply chain.

Agent-based modeling (ABM) is well suited to this class of problems because it can represent suppliers, carriers, receivers, and end consumers as heterogeneous agents with distinct objectives and behavioral rules that interact with each other and with the transportation network. System-level outcomes emerge from those interactions rather than being imposed by an aggregate demand function, which lets an ABM express how logistics choices respond to infrastructure constraints, regulatory changes, and shocks. Sourcing is the first of those choices in the decision chain. Once a receiver has selected a supplier, that choice constrains the subsequent mode, size, and routing decisions. Hence, an accurate and calibrated supplier selection layer is a prerequisite for any freight model that aims to capture the network-level consequences of sourcing behavior.

Solving the supplier selection problem at national scale is a distinct problem from doing it regionally. In metropolitan areas (depending on the size), candidate supplier-receiver relationships can be sampled and evaluated with a single optimization problem~\citep{ismael_cokyasar_2026_regional_supplier_selection}. At national scale, however, that approach is not viable due to the extensively large candidate space. Existing national freight ABMs sidestep this problem in different ways, where some assign establishments probabilistically after synthesizing shipments, others reconcile aggregate demand without enforcing full establishment-level mass balance. None of them, to our knowledge, produce establishment-to-establishment trade pairs that simultaneously respect national commodity OD flows, industry-pair budgets, and individual establishment capacities. A separate literature on firm-level network reconstruction recovers unobserved firm-to-firm networks from aggregate constraints, though in monetary units and without spatial controls~\citep{ialongo_etal_2022_dutch,fessina_etal_2026_firm_networks}. What is missing is a realization in physical commodity tons that honors all three controls at once together with an observed shipping-distance distribution.

This paper addresses that gap by developing a national supplier selection framework that turns the aggregate controls that transportation planners actually have: Freight Analysis Framework (FAF) county OD flows, Commodity Flow Survey (CFS) distance distribution, Bureau of Economic Analysis (BEA) industry linkages, and county North American Industry Classification System (NAICS) employment---into a synthetic establishment-level network suitable for use as input to a freight ABM. The framework extends the regional supplier selection model~\citep{ismael_cokyasar_2026_regional_supplier_selection} in scope and formulation. Its three specific contributions are:
\begin{enumerate}
    \item A staged framework that carries county OD, commodity, industry-pair, and establishment-capacity controls forward through five stages (A-E), combining linear programs (LPs) where joint balancing matters with sparsification heuristics where computational tractability matters.
    \item A national-scale implementation covering the full domestic establishment population of the contiguous United States (10.1 million establishments), together with a one-factor sensitivity analysis on three parameter families and a ten-seed replication study that separates stable aggregate behavior from stochastic pair-level variation.
    \item A nearshoring case study that reallocates domestic manufacturing capacity for three commodities from Southern California to Texas as a proxy for the short-run freight response to a shift in import geography, and quantifies how the impact depends on the baseline supply-chain footprint of each commodity.
\end{enumerate}

The rest of the paper is organized as follows. \Cref{sec:lit} reviews related work in supplier selection and freight ABMs. \Cref{sec:method} presents the framework. \Cref{sec:data} describes the data and settings. \Cref{sec:results} reports calibration and computational results, and \Cref{sec:sensitivity} evaluates sensitivity and stochastic robustness. \Cref{sec:case} applies the framework to a nearshoring case study, and \Cref{sec:discussion} closes with limitations, implications, and future work.

\section{Literature Review}\label{sec:lit}

Supplier selection is studied in Operations Research (OR), supply-chain management, and freight transportation modeling from different angles. OR asks how a buyer should evaluate suppliers or allocate orders among them on cost, quality, risk, capacity, and service. Freight ABMs ask how establishment decisions generate shipments, logistics choices, and network demand. A national supplier selection framework for freight simulation needs choices that are behaviorally plausible at the establishment level and also consistent with observed freight controls.

\subsection{Supplier Selection in Operations Research}

Two related problem classes dominate the OR literature. Supplier evaluation ranks a limited set of known candidates on criteria such as cost, capacity, quality, delivery performance, reliability, and risk~\citep{sarkar_mohapatra_2006,chan_kumar_2007,ho_xu_dey_2010}. It is usually framed as a multi-criteria decision-making problem in which qualitative preferences and quantitative constraints coexist~\citep{de_boer_labro_morlacchi_2001,chai_liu_ngai_2013,taherdoost_brard_2019}, and solved with the Analytic Hierarchy Process, the Analytic Network Process, Data Envelopment Analysis, or their fuzzy and hybrid variants~\citep{ishizaka_2012,onuut_2009,saen_2010}. Order allocation then splits procurement volumes across the selected suppliers under capacity, budget, multi-product, or coordination constraints, using linear, goal, mixed-integer, or non-linear programs~\citep{demirtas_2009,razmi_2009,moheb_alizadeh_handfield_2019,ventura_2021}. In both classes the decision-maker is a single buyer, the candidate pool is small and known in advance, and the output is a procurement ranking or purchasing plan rather than a spatially explicit shipment network.

\subsection{Supplier Selection in Freight Agent-Based Models}

Freight ABMs form supplier-receiver relationships inside the simulation rather than on behalf of a single buyer, building on early conceptual work on heterogeneous actors, market interactions, and contracts among shippers, carriers, producers, and consumers~\citep{roorda_2009}. Operational systems differ in how the relationship is formed. In some, it is an explicit contract or partnership: CRISTAL lets firms form supply-chain partnerships that link urban freight to national and global supply chains~\citep{stinson_mohammadian_2022}, and SimMobility Freight represents commodity contracts together with logistics, vehicle-operation, and parking decisions at a disaggregate urban level~\citep{sakai_2020}. In others, it is a by-product of shipment synthesis, with demand generated from firm attributes and then attached to firm pairs: FAME generates freight demand from aggregate firm behavior~\citep{samimi_2014}, MASS-GT combines discrete-choice and optimization models calibrated against multiple logistics and traffic data sources~\citep{de_bok_2018,de_bok_2025}, and SynthFirm synthesizes a national firm population together with the business-to-business commodity flows between firms~\citep{spurlock_2024}. POLARIS, the platform this work targets, integrates passenger and freight simulation in a single platform~\citep{auld_2016,zuniga_2023} and uses regional optimization model for selecting suppliers ~\citep{ismael_cokyasar_2026_regional_supplier_selection}. Across these designs the pairing rule is predominantly probabilistic, driven by firm size, industry, distance, or cost, which is computationally efficient at the scale each system targets.

A few models treat supplier choice explicitly. \citet{wisetjindawat_sano_matsumoto_2006} formulated customers' choice of suppliers and purchase quantities as a discrete-choice commodity-distribution problem with spatial interactions, and \citet{sakai_etal_2020_supplier_selection} jointly estimated supplier and distribution-channel choice for metropolitan commodity flows with an error-component logit mixture model. \citet{pourabdollahi_2017} coupled behavioral interaction and optimization by embedding supplier decisions in an agent-based computational-economics framework. The direct antecedent of this paper is the regional model of \citet{ismael_cokyasar_2026_regional_supplier_selection}, which matches establishments in freight ABM regions using industry trade relationships, transportation costs, and a supplier rating while reproducing regional shipping-distance patterns. That model also handles imports and exports, which the present study leaves out of scope. The present study keeps its problem definition and its calibration against an observed shipping-distance distribution rather than assumed behavioral parameters. It departs from that model by replacing a single sampled optimization with a five-stage framework as explained throughout the paper.

\subsection{Firm-Level Network Reconstruction}

A parallel literature in economics and complex systems reconstructs unobserved firm-to-firm networks from aggregate node strengths and sector-pair flow constraints, generally with maximum-entropy or gravity-type methods. \citet{ialongo_etal_2022_dutch} reconstruct the Dutch input-output network while preserving each firm's input and output flows per product type, and validate the result against two large transaction datasets. \citet{fessina_etal_2026_firm_networks} benchmark four models against Ecuador's complete production network, compiled from value-added-tax records, and find that a gravity specification corrected for firm-specific, sector-disaggregated input requirements performs best. Using Ecuadorian records as well, \citet{bacilieri_astudillo_2023_reconstruction} find that maximum-entropy reconstruction recovers the distribution of link weights well but individual link weights poorly. Related work imposes industry-pair constraints in expectation~\citep{devetak_mandel_2026_industry_aware} and scales reconstruction to large supply networks with multi-scale ensembles~\citep{ialongo_etal_2024_multiscale}.

This stream matters here for two reasons. It shows that recovering firm-level trade from aggregate constraints is tractable and, where a complete national register exists, directly verifiable, which no publicly available U.S. dataset currently permits. Its central finding, that aggregate and distributional structure is recoverable while individual links need averaging results of multiple seeds, as will be shown later in \Cref{sec:sensitivity}. The two literatures differ in objective rather than mathematics. Reconstruction operates on monetary values covering all business-to-business exchange, including services, imposes no spatial constraint, and reports expectations over an ensemble. A freight ABM instead requires annual tonnage by commodity on county pairs whose distance distribution matches observation, bounded by physical establishment capacity, and delivered as one auditable realization that a downstream simulator can consume.

\subsection{Research Gap and Contribution}

The literature therefore leaves a specific gap: no computationally tractable national method constructs establishment-to-establishment trading relationships in physical tons while jointly preserving external flow controls. The next section develops such a method.

\section{Methodology}\label{sec:method}

\begin{figure}[!htbp]
    \centering
    \includegraphics[width=0.90\linewidth]{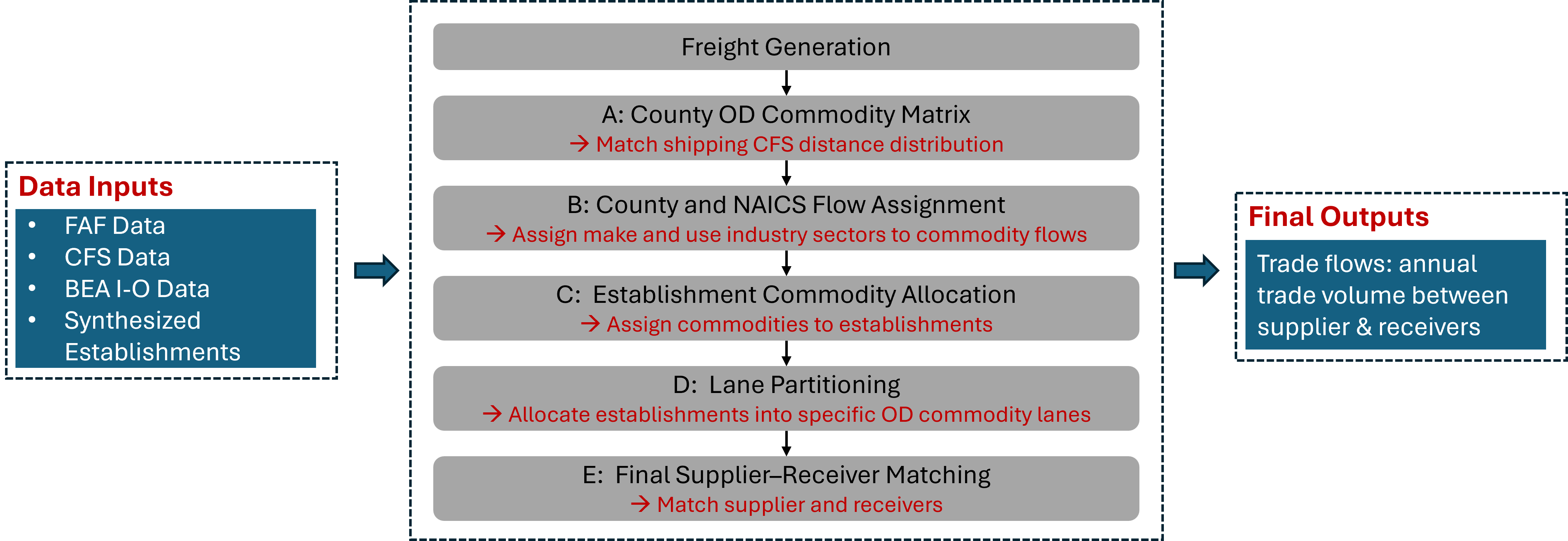}
    \caption{National supplier selection framework.}
    \label{fig:framework_overview}
\end{figure}

The framework transforms aggregate commodity-flow controls into establishment-level supplier-receiver relationships. \Cref{fig:framework_overview} shows its steps and their implementation sequence.

A staged framework is used because no single target determines the whole assignment, so each step provides more detailed targets for the next. County OD flows give spatial commodity controls but not industries, so Step A fits those flows and Step B assigns producer-consumer industry pairs to them. The county-NAICS budgets from the freight-generation step add industries but not establishments, so Step C allocates commodity capacity to individual establishments. Establishment capacities set individual targets but not the lanes served, so Step D restricts each establishment to selected OD lanes. Lanes determine which county pairs an establishment serves but not which partners within them, so Step E constructs the final trade pairs, directly where a block, i.e., one OD-commodity-sector cell, has a single supplier or receiver, and by linear programming where it holds several of each. Each stage passes a larger, more detailed target set to the next, with upstream margins preserved to the minimal residuals each stage's diagnostics quantify.

Earlier work on individual metropolitan regions solved supplier selection as a single optimization problem with no staged decomposition, evaluating between 393 million and one billion candidate variables for the Atlanta and Los Angeles metropolitan areas, respectively, and relying on candidate sampling and serial subproblems to stay tractable~\citep{ismael_cokyasar_2026_regional_supplier_selection}. However, for the national scale, even after Steps A-C restrict the national spatial, industry, and commodity space, the reconstructed pre-Step-D candidate space still contains 1.24 trillion potential supplier-receiver variables across 36.21 million OD-commodity lanes. That number is a lower bound, as it ignores the still larger pre-Step-B combinations, but it is enough to explain why lane partitioning in Step D and block decomposition in Step E are necessary. The framework sidesteps a massive formulation by first shrinking the solution space through Steps A-D and then solving independent OD-commodity blocks.

The design cleanly separates behavioral structure from computational tractability. Steps B and E use LPs where joint balancing matters. Steps C and D build sparse establishment and lane candidate sets with heuristics, because the choice of which establishments to include is a modeling decision rather than an optimization outcome, since receivers would not consider every supplier in the country as a potential partner.

To ensure clarity and consistency, calligraphic letters denote sets, lowercase Roman letters denote indices or variables, uppercase Roman letters denote parameters, Greek letters denote coefficients, and blackboard bold letters denote domains. Superscripts distinguish production and attraction quantities where needed. \Cref{tab:sets_params} and~\Cref{tab:vars} summarize the notation used in the formulation. Symbols used only inside a single algorithm are not repeated in the notation tables. Instead, each algorithm is preceded by a short list of the local variables it uses.

\begin{table}[!htbp]
\footnotesize
\caption{Sets, indices, and parameters.}\label{tab:sets_params}
\begin{tabularx}{\linewidth}{lX}
\toprule
\textbf{Symbol} & \textbf{Definition} \\
\midrule
\multicolumn{2}{l}{\textit{Indices and sets}} \\
$\mathcal{O}$ & Set of counties; $o$ indexes an origin and $d$ a destination \\
$\mathcal{C}$ & Set of commodity groups; $c$ indexes a commodity \\
$\mathcal{M},\mathcal{U}$ & Sets of supplier and receiver NAICS sectors; $m\in\mathcal{M}$ and $u\in\mathcal{U}$, respectively \\
$b$ & Index of a shipping-distance bin \\
$\mathcal{Z}$ & set of FAF zones, indexed by $z_o$ and $z_d$, representing origin zone and destination zone, respectively\\
$e,i,j$ & Establishment indices; $e$ for general use, and $i$ denotes a supplier, $j$ a receiver \\
$g$ & County-NAICS group in Step C: $g=(o,m)$ on the supplier side and $g=(d,u)$ on the receiver side \\
$z(o)$ & Function returning the FAF zone containing county $o$ \\
$\mathcal{N}_g$ & Establishments in county-NAICS group $g$ \\
$\mathcal{I}_{odc},\mathcal{J}_{odc}$ & Supplier and receiver establishments in Step E block $(o,d,c)$ (those with positive Step D lane tons) \\
$\mathcal{K}_{odc}$ & Supplier-receiver NAICS pairs with $y_{odmuc}>0$ from Step B \\
$\mathcal{E}_{odc}$ & Allowed edges in Step E: $\{(i,j):i\in\mathcal{I}_{odc},\,j\in\mathcal{J}_{odc},\,(m_i,u_j)\in\mathcal{K}_{odc}\}$ \\
\midrule
\multicolumn{2}{l}{\textit{Freight generation and Step A}} \\
$P_{oc}$ & Balanced annual production of commodity $c$ in county $o$ (tons) \\
$A_{dc}$ & Balanced annual attraction of commodity $c$ in county $d$ (tons) \\
$D_{od}$ & Great-circle distance between counties $o$ and $d$ (miles) \\
$P_{omc},A_{duc}$ & Production and attraction \textit{budgets}: tons of commodity $c$ attributed to NAICS $m$ in origin $o$ and to NAICS $u$ in destination $d$ \\
$Q_e^P,Q_e^A$ & Establishment $e$ production and consumption capacities (tons); we write $Q_e$ when the side is clear from context \\
$\widehat F^{\mathrm{FAF}}_{z_o z_d c}$ & FAF zone-to-zone commodity flow (tons) \\
$T_c$ & National total for commodity $c$: FAF zonal total $\sum_{z_o,z_d}\widehat F^{\mathrm{FAF}}_{z_oz_dc}$, which county production and attraction reproduce by construction \\
$\mathcal{W}_c$ & Candidate county pairs for commodity $c$: positive production, attraction, and FAF zonal flow \\
$\delta_{bc}$ & Tabulated shipping-distance deterrence weight for bin $b$ and commodity $c$\\
$\mathrm{SAE}_c$ & Sum of absolute error between modeled and CFS distance-bin shares for commodity $c$\\
$F_{odc}$ & Fitted county OD flow of commodity $c$ from $o$ to $d$ (Step A output, tons) \\
\midrule
\multicolumn{2}{l}{\textit{Step B}} \\
$I_{muc}$ & Commodity-specific Input-Output (IO) compatibility weight for NAICS pair $(m,u)$ and commodity $c$ \\
$W^{P}_{dmc},W^{A}_{ouc}$ & Step B.1 and Step B.2 objective coefficients built from $I_{muc}$ (Eqs.~\ref{eq:stepb1_weight}, \ref{eq:stepb2_weight}) \\
\midrule
\multicolumn{2}{l}{\textit{Step C}} \\
$Q^{\mathrm{ref}}$ & Side-specific national capacity at quantile $\eta_Q$; used as a reference in the log-capacity score \\
$\eta_Q$ & Quantile of the national capacity distribution used to set $Q^{\mathrm{ref}}$ \\
$\phi_e$ & Within-group capacity rank of establishment $e$, normalized so smallest $=0$ and largest $=1$ \\
$\sigma_e$ & Log-capacity score of establishment $e$ in $[0,1]$; used to scale $K_e$ \\
$K_e$ & Initial number of commodities assigned to establishment $e$ before residual clearing \\
$K_P^{\max},K_A^{\max}$ & Upper endpoints of $K_e$ on the supplier and receiver sides \\
$z^{\min}$ & Output threshold used in Steps C and D: allocations below $z^{\min}$ are dropped \\
\midrule
\multicolumn{2}{l}{\textit{Step D}} \\
$T^P_{odmc}$ & Step D supplier-side lane target for $(o,d,m,c)$: $T^P_{odmc}=\sum_u y_{odmuc}$ \\
$T^A_{oduc}$ & Step D receiver-side lane target for $(o,d,u,c)$: $T^A_{oduc}=\sum_m y_{odmuc}$ \\
$\beta^{\mathrm{small}},\beta^{\mathrm{large}}$ & Distance-decay coefficients applied to the smallest ($\phi_e{=}0$) and largest ($\phi_e{=}1$) establishments \\
$\beta_e$ & Distance-decay coefficient for establishment $e$: linear interpolation of $\beta^{\mathrm{small}},\beta^{\mathrm{large}}$ using $\phi_e$ \\
$\omega_{el}$ & Sampling weight of candidate lane $l=(o,d,c)$ when drawing an assignment for establishment $e$ \\
$\Delta$ & Assignment chunk size: maximum tons committed in a single stochastic draw \\
\midrule
\multicolumn{2}{l}{\textit{Step E}} \\
$P_i$ & Step D supplier-side lane tons for supplier $i$ in a given block $(o,d,c)$ \\
$A_j$ & Step D receiver-side lane tons for receiver $j$ in a given block $(o,d,c)$ \\
$T_{mu}$ & Step B NAICS-pair target tons for $(m,u)$ within a given block $(o,d,c)$ \\
$U$ & Soft upper bound on any single supplier-receiver trade flow (tons per year) \\
$\psi_i,\psi_j$ & Ranks of $P_i$ and $A_j$ within the current Step E block, each normalized to $[0,1]$, distinct from the county-NAICS group rank $\phi_e$ \\
$S_{ij}$ & Size-similarity score for edge $(i,j)$: $S_{ij}=1-|\psi_i-\psi_j|\in[0,1]$ \\
\bottomrule
\end{tabularx}
\end{table}

\begin{table}[!htbp]
\footnotesize
\caption{Variables. All are nonnegative reals ($\mathbb{R}_{+}$).}\label{tab:vars}
\begin{tabularx}{\linewidth}{lX}
\toprule
\textbf{Symbol} & \textbf{Definition} \\
\midrule
$p_{odmc}$ & Step B.1: tons of commodity $c$ from supplier NAICS $m$ in origin $o$ shipped to destination $d$ \\
$a_{oduc}$ & Step B.2: tons of commodity $c$ consumed by receiver NAICS $u$ in destination $d$ and sourced from origin $o$ \\
$y_{odmuc}$ & Step B.3: tons of commodity $c$ from NAICS $m$ to NAICS $u$ on OD lane $(o,d)$ \\
$z_{ec}$ & Step C: tons of commodity $c$ allocated to establishment $e$ \\
$f_{gc}$ & Step C unmet-target tons for group $g$, commodity $c$: demand that cannot be placed within available establishment capacity \\
$h^{P}_{iodc}$ & Step D: tons of commodity $c$ from supplier $i$ assigned to destination $d$ (supplier's own county is implicit in $i$) \\
$h^{A}_{jodc}$ & Step D: tons of commodity $c$ to receiver $j$ assigned from origin $o$ (receiver's own county is implicit in $j$) \\
$x_{ij}$ & Step E and case study: annual tons shipped from supplier $i$ to receiver $j$ within one OD-commodity block or subset LP \\
$q_{ij}$ & Slack that allows $x_{ij}$ to exceed the soft upper bound $U$ \\
$s_i^{+},s_i^{-}$ & Supplier balance shortage and excess (Step E and subset LP) \\
$r_j^{+},r_j^{-}$ & Receiver balance shortage and excess (Step E and subset LP) \\
$n_{mu}^{+},n_{mu}^{-}$ & NAICS-pair balance shortage and excess (Step E only) \\
\bottomrule
\end{tabularx}
\end{table}

\subsection{Freight Generation}

Freight Generation (FG) is a necessary initial step to quantify the tonnage produced and consumed by establishments and their counties per commodity. FG produces four controls used by the supplier selection framework: (1) balanced county commodity production $P_{oc}$, (2) balanced county commodity attraction $A_{dc}$, and (3) total establishment production $Q_e^P$ and (4) consumption $Q_e^A$ capacities. The initial county OD-commodity targets are disaggregated from FAF flows using county employment and commodity-incidence weights, such that only employment of sectors interacting with this commodity is considered. It therefore preserves FAF flows while providing an initial county-pair pattern. National production and attraction are reconciled by commodity before any industry or establishment allocation. Throughout the remainder of the paper, $P_{oc}$ and $A_{dc}$ refer to these balanced quantities. Their totals equal the outbound and inbound county OD flow totals, respectively.

The next step assigns each county commodity total to the industries that plausibly produced or consumed it. The industry-level allocations are called commodity budgets throughout the paper. The production budget $P_{omc}$ specifies how many tons of commodity $c$ can be attributed to supplier NAICS $m$ in county $o$, and the attraction budget $A_{duc}$ gives the corresponding tons for receiver NAICS $u$ in county $d$. Budgets are targets used later by Step B, not supplier-receiver transactions.

Budget construction begins by translating industry-to-industry dollar flows into commodity-specific tons. The BEA Use table records dollar flows between producer and consumer industries but does not identify freight commodities. The producer and consumer commodity-incidence tables from \citet{pourabdollahi_2017} indicate which commodities each NAICS sector produces and consumes. Each BEA dollar flow between a producer and a consumer industry is therefore split among commodities in proportion to the product of the producer and consumer incidence weights, so a commodity receives a share of the dollar flow only when both industries are associated with it. The resulting commodity-specific dollar flows are then converted to tons using FAF value-per-ton factors. Summing over consumers yields each producer NAICS sector's national share of the commodity, and summing over producers yields each consumer NAICS sector's national share.

Since the incidence weights are approximate, this construction can occasionally credit a NAICS sector with more of a commodity than its total BEA output could potentially support. A cap-and-renormalize adjustment corrects the outliers. For each side, the implied national tonnage of each NAICS is compared against its BEA-derived tonnage cap. Sectors that exceed the cap have their commodity shares scaled down proportionally, and each commodity's share distribution is then renormalized so it still sums to one. The reduction shifts tonnage toward the other NAICS sectors that produce or consume the same commodity, which are usually the ones that should have dominated. This repeats until no sector exceeds its cap or the iteration limit is reached.

The final part localizes the national shares. Wages are used as a geographic proxy, i.e., county $o$'s share of national wages in NAICS $m$ approximates the fraction of that NAICS's activity taking place in county $o$. Within each (county, commodity), the local weights, i.e., the national producer share multiplied by the county wage share (and their receiver-side counterparts), are normalized across NAICS and multiplied by the balanced county totals $P_{oc}$ and $A_{dc}$, yielding the budgets $P_{omc}$ and $A_{duc}$. County-level 3-digit NAICS budgets are then split among 4-digit sectors in proportion to establishment employment, and applying the resulting 4-digit tons-per-employee rates to each establishment's employment gives the establishment annual capacities $Q_e^P$ and $Q_e^A$. The commodity-specific establishment allocations are estimated later in Step C. 

The BEA Use table records services and other output that never moves as freight, so its dollar flows are not goods flows. The incidence tables and the cap-and-renormalize step bound this but cannot remove it, and the conversion to tons assumes a single national value-per-ton factor for each commodity. This reflects the current state of publicly available freight data, in which no authoritative source directly reports commodity tonnage by NAICS. It sits at the input layer rather than in the algorithm, so a more direct data source can be substituted without major changes to the remaining procedure. Finally, although this paper uses derived FAF demand as baseline values, these values can be swapped with any regression equations that predict production and attraction of different commodities to represent different scenarios not modeled by FAF.

\subsection{Step A: County OD Commodity Matrix}

Step A constructs the county OD-commodity matrix used downstream. It fits an initial county-pair allocation to three aggregate controls, namely county production, county attraction, and FAF zone-to-zone OD flows, while fitting a commodity-specific shipping-distance deterrence against the observed CFS shipping-distance distribution. That distribution is aggregated over ten shipping-distance bins which run from under 50 miles to over 3{,}000 miles. The deterrence carries one weight per bin and is fitted separately for each commodity group, so ten weights are estimated for each of the studied commodity groups. All three controls can be met simultaneously, so they are imposed as hard constraints. The CFS distribution generally cannot be met as well, because the county pairs carrying positive FAF flow need not span the distance bins in exactly the proportions CFS reports. It is therefore treated as a fitted objective rather than a fourth control.

Step A therefore proceeds as two nested loops, run independently for each commodity group. The ten bin weights of a commodity are collected in a deterrence table, and the two loops split the work of setting it. The inner loop holds that table fixed and runs an iterative proportional fitting (IPF) pass, scaling county rows, county columns, and FAF zone-pair totals in turn until all three controls hold. Because the controls are jointly feasible, this pass converges to a single matrix, so every deterrence table corresponds to exactly one county OD matrix. The outer loop searches over those tables, revising the weights to close the gap between the resulting distance distribution and the CFS target. Step A returns the fitted flows together with the deterrence table that produced them. The weight revision is applied at the start of an iteration and the balancing pass immediately after it, so the three controls hold at exit however the loop is left. \Cref{alg:step_a} states the implemented procedure.

Let the function $z(\cdot)$ yield the FAF zone containing a given county, and let $T_c$ denote the national total for commodity $c$. County production and attraction are employment disaggregations of the FAF zonal outflows and inflows, so
\begin{align}
    T_c=\sum_{o\in\mathcal{O}}P_{oc}=\sum_{d\in\mathcal{O}}A_{dc}
       =\sum_{z_o\in\mathcal{Z}}\sum_{z_d\in\mathcal{Z}}\widehat F^{\mathrm{FAF}}_{z_o z_d c}
    \qquad \forall c\in\mathcal{C},
    \label{eq:stepa_total}
\end{align}
and the three controls are stated on a common tonnage scale. The three exact margins are
\begin{align}
    &\sum_{d\in\mathcal{O}} F_{odc} = P_{oc}
      && \forall o\in\mathcal{O},\,c\in\mathcal{C}, \label{eq:stepa_prod}\\
    &\sum_{o\in\mathcal{O}} F_{odc} = A_{dc}
      && \forall d\in\mathcal{O},\,c\in\mathcal{C}, \label{eq:stepa_attr}\\
    &\sum_{o:z(o)=z_o,\; d:z(d)=z_d} F_{odc} = \widehat F^{\mathrm{FAF}}_{z_o z_d c}
      && \forall z_o\in\mathcal{Z},z_d\in\mathcal{Z},c\in\mathcal{C}, \label{eq:stepa_faf}
\end{align}
where $\widehat F^{\mathrm{FAF}}_{z_o z_d c}$ is the balanced FAF zonal commodity flow tonnage. The three are compatible because they are three aggregations of one underlying allocation: the employment-based county disaggregation that produces $P_{oc}$ and $A_{dc}$ itself induces a county-pair matrix satisfying \Crefrange{eq:stepa_prod}{eq:stepa_faf}, so the feasible set is non-empty and the IPF pass has a solution to converge to. Convergence is measured one control family at a time: the absolute differences between achieved and target margins are summed over that family's entries and divided by $T_c$, and the balancing pass exits once the largest of the three falls to $10^{-8}$, or after 400 passes. Modeled distances are great-circle distances between counties, consistent with the great-circle distance CFS reports and from which the target shares are built. The modeled share of a bin is the tonnage carried by the county pairs whose distance falls in it, as a fraction of $T_c$, and the outer loop minimizes $\mathrm{SAE}_c$, the sum over the ten bins of the absolute difference between the modeled and CFS shares. 

With the three margins imposed, the fitted matrix is a doubly-constrained gravity model with a zone-pair fixed effect and an empirical distance deterrence. On the candidate county pairs $\mathcal{W}_c=\{(o,d):P_{oc}>0,\;A_{dc}>0,\;\widehat F^{\mathrm{FAF}}_{z(o)z(d)c}>0\}$, each cell is determined by four multiplicative terms: an origin-county balancing factor, a destination-county balancing factor, a FAF zone-pair balancing factor, and the deterrence weight for its distance bin. IPF adjusts the first three factors until \Crefrange{eq:stepa_prod}{eq:stepa_faf} are satisfied. The initial seed $P_{oc}A_{dc}$ is therefore only a starting point. Its origin and destination components are already represented by the two county balancing factors after IPF converges, so they do not remain as separate terms in the fitted matrix. Likewise, multiplying every distance-deterrence weight by the same constant does not change the final allocation: the balancing factors rescale to satisfy the same margins. Thus, only the relative values of $\delta_{\cdot c}$ matter, and the normalization $\max_b\delta_{bc}=1$ leaves nine free weights for each commodity. This set also fixes what Step A cannot change: a county with no employment in commodity $c$ has $P_{oc}=0$, falls outside $\mathcal{W}_c$, and receives no tonnage. Step A therefore allocates tonnage only among the county pairs made available by freight generation; it does not create new county-commodity activity.

The fit starts from unit deterrence weights, and each outer-loop update multiplies a bin's weight by the ratio of its CFS target share to its modeled share. The loop performs at most 200 updates per commodity and stops early when an update improves $\mathrm{SAE}_c$ by no more than $2\times10^{-5}$. It retains the matrix and deterrence table that achieve the lowest $\mathrm{SAE}_c$, rather than necessarily the final iteration, and removes cells below 0.1 ton from the output.

\begin{algorithm}[!htb]
\footnotesize
\caption{Step A: deterrence fitting under county and FAF margins}\label{alg:step_a}
\KwIn{County controls $P_{oc},A_{dc}$; FAF controls $\widehat F^{\mathrm{FAF}}_{z_oz_dc}$; county-pair distances; CFS distance-bin shares}
\KwOut{Fitted county OD flows $F_{odc}$ and deterrence weights $\delta_{\cdot c}$}
\ForEach{commodity $c\in\mathcal{C}$}{
  $T_c\leftarrow\sum_{z_o\in\mathcal{Z}}\sum_{z_d\in\mathcal{Z}}\widehat F^{\mathrm{FAF}}_{z_oz_dc}$; form $\mathcal{W}_c$ and assign each $(o,d)\in\mathcal{W}_c$ to its distance bin\;
  $\delta_{bc}\leftarrow1$ for every bin $b$;\ \ $F_{odc}\leftarrow P_{oc}A_{dc}\delta_{bc}$ on $\mathcal{W}_c$ and $0$ elsewhere, with $b$ the bin of $(o,d)$\;
  \For{$t\leftarrow1$ \KwTo $200$}{
    \If{$t>1$}{
      $\delta_{bc}\leftarrow\delta_{bc}\cdot(\text{CFS share of bin }b)/(\text{modeled share of bin }b)$, rescaled so $\max_b\delta_{bc}=1$\;
      carry the balanced matrix forward: scale each $F_{odc}$ by the ratio of its bin's new weight to its old one\;
    }
    \Repeat{the largest relative margin deviation is at most $10^{-8}$, or after 400 passes}{
      $F_{odc}\leftarrow F_{odc}\,P_{oc}\big/\sum_{d'\in\mathcal{O}}F_{od'c}$\;
      $F_{odc}\leftarrow F_{odc}\,A_{dc}\big/\sum_{o'\in\mathcal{O}}F_{o'dc}$\;
      $F_{odc}\leftarrow F_{odc}\,\widehat F^{\mathrm{FAF}}_{z(o)z(d)c}\big/\sum_{o':z(o')=z(o)}\ \sum_{d':z(d')=z(d)}F_{o'd'c}$\;
    }
    $\mathrm{SAE}_c\leftarrow$ summed absolute difference between the modeled bin shares, each bin's tonnage divided by $T_c$, and the CFS shares\;
    \lIf{$\mathrm{SAE}_c$ is the lowest so far}{retain $F_{odc}$ and $\delta_{\cdot c}$}
    \lIf{at least four updates have run and $\mathrm{SAE}_c$ improved by at most $2\times10^{-5}$}{break}
  }
  Return the retained $F_{odc}$, keeping cells above $0.1$ ton, with its $\delta_{\cdot c}$\;
}
\end{algorithm}

\subsection{Step B: County and NAICS Flow Assignment} 

Step B breaks each county OD-commodity flow into supplier and receiver county-NAICS pairs. FG followed by Step A provided the following targets: (1) NAICS sector production of a given commodity at any origin, (2) NAICS sector consumption of a given commodity at any destination, and (3) tonnage flows between origin and destination counties for each commodity. However, there is no information on which producing NAICS sector in the origin county sends this commodity to which receiving NAICS at the destination county. Step B quantifies this unknown variable by solving this problem for each commodity in three sub-steps. In each sub-step, the sums are restricted to the sectors and destinations with positive budgets and flows.

Step B.1 assigns origin production by supplier NAICS to destination counties. Fix an origin $o$ and commodity $c$, and let $p_{odmc}$ denote the tons from supplier NAICS $m$ in $o$ shipped to destination $d$. Step B.1 solves
\begin{align}
    \max_{p\ge 0}\quad & \sum_{d\in\mathcal{O},m\in\mathcal{M}} W^{P}_{dmc}\,p_{odmc} \label{eq:stepb1_obj}\\
    \text{s.t.}\quad
    & \sum_{d\in\mathcal{O}} p_{odmc}=P_{omc} && \forall m\in\mathcal{M}, \label{eq:stepb1_prod}\\
    & \sum_{m\in\mathcal{M}} p_{odmc}=F_{odc} && \forall d\in\mathcal{O}. \label{eq:stepb1_od}
\end{align}
The objective coefficient rewards assignments with stronger IO compatibility which originates from the BEA Use tables after processing with the production and consumption incidence matrices as in the FG step:
\begin{align}
    W^{P}_{dmc}=\sum_{u\in\mathcal{U}} I_{muc}\,A_{duc}. \label{eq:stepb1_weight}
\end{align}
Constraint~\eqref{eq:stepb1_prod} fully allocates every producer-NAICS budget in origin $o$, and constraint \eqref{eq:stepb1_od} preserves the OD destination totals.

Step B.2 is the mirror image for consumption. Fix a destination $d$ and commodity $c$, and let $a_{oduc}$ denote the tons consumed by receiver NAICS $u$ in $d$ and sourced from origin $o$. Step B.2 solves
\begin{align}
    \max_{a\ge 0}\quad & \sum_{o\in\mathcal{O},u\in\mathcal{U}} W^{A}_{ouc}\,a_{oduc} \label{eq:stepb2_obj}\\
    \text{s.t.}\quad
    & \sum_{o\in\mathcal{O}} a_{oduc}=A_{duc} && \forall u\in\mathcal{U}, \label{eq:stepb2_cons}\\
    & \sum_{u\in\mathcal{U}} a_{oduc}=F_{odc} && \forall o\in\mathcal{O},\label{eq:stepb2_od}
\end{align}
with the complementary objective coefficient
\begin{align}
    W^{A}_{ouc}=\sum_{m\in\mathcal{M}} P_{omc}\,I_{muc}. \label{eq:stepb2_weight}
\end{align}

Step B.3 combines the two sides on each OD-commodity lane. Fix $(o,d,c)$, and let $y_{odmuc}$ denote the tons from supplier NAICS $m$ to receiver NAICS $u$. Step B.3 solves
\begin{align}
    \max_{y\ge 0}\quad & \sum_{m\in\mathcal{M},u\in\mathcal{U}} I_{muc}\,y_{odmuc} \label{eq:stepb3_obj}\\
    \text{s.t.}\quad
    & \sum_{u\in\mathcal{U}} y_{odmuc}=p_{odmc} && \forall m\in\mathcal{M}, \label{eq:stepb3_sup}\\
    & \sum_{m\in\mathcal{M}} y_{odmuc}=a_{oduc} && \forall u\in\mathcal{U}. \label{eq:stepb3_rec}
\end{align}
The objective rewards compatible industry pairs, constraint \eqref{eq:stepb3_sup} preserves the supplier-NAICS margin from Step B.1, and constraint \eqref{eq:stepb3_rec} preserves the receiver-NAICS margin from Step B.2. The output variable $y_{odmuc}$ is used by subsequent steps.

Computationally, Step B is decomposed because the Step B.1, Step B.2, and Step B.3 subproblems are independent after conditioning on a commodity, origin, and destination, i.e., a lane, allowing them to be solved in parallel. Each sub-LP requires two independent totals, a producer-budget total and an OD-flow total, to be equal. Upstream rounding and thresholds can leave them slightly different, in which case no allocation satisfies both constraints and the LP is infeasible. Margin rescaling scales one side to match the other before solving.

\begin{proposition}[Step B mass balance]\label[prop]{prop:stepb_balance}
    Fix a commodity $c\in\mathcal{C}$ and let $F_{odc}$, $P_{omc}$, and $A_{duc}$ denote the Step B inputs, after margin rescaling where it is applied. Suppose that
    \begin{align*}
        \sum_{m\in\mathcal{M}} P_{omc}=\sum_{d\in\mathcal{O}} F_{odc} \quad \forall o\in\mathcal{O},
        \qquad
        \sum_{u\in\mathcal{U}} A_{duc}=\sum_{o\in\mathcal{O}} F_{odc} \quad \forall d\in\mathcal{O}.
    \end{align*}
    Then the Step B.1, Step B.2, and Step B.3 LPs are feasible and attain their optima, and any collection of optimal solutions $\{y_{odmuc}\}$ preserves the county OD flows, the producer-NAICS budgets, and the consumer-NAICS budgets \textit{exactly}, that is,
    \begin{align}
        \sum_{m\in\mathcal{M},u\in\mathcal{U}} y_{odmuc}&=F_{odc} && \forall o\in\mathcal{O},d\in\mathcal{O}, \label{eq:prop1_od}\\
        \sum_{d\in\mathcal{O},u\in\mathcal{U}} y_{odmuc}&=P_{omc} && \forall o\in\mathcal{O},m\in\mathcal{M}, \label{eq:prop1_prod}\\
        \sum_{o\in\mathcal{O},m\in\mathcal{M}} y_{odmuc}&=A_{duc} && \forall d\in\mathcal{O},u\in\mathcal{U}. \label{eq:prop1_cons}
    \end{align}
\end{proposition}

\begin{proof}
    Fix an origin $o$. If $\sum_{m\in\mathcal{M}}P_{omc}>0$, the point $p_{odmc}=P_{omc}F_{odc}/\sum_{m'\in\mathcal{M}}P_{om'c}$ satisfies \labelcref{eq:stepb1_prod,eq:stepb1_od} because the two totals are equal; otherwise, all data are zero and $p=0$ is feasible. Every feasible point satisfies $0\le p_{odmc}\le F_{odc}$, so the feasible region is nonempty and bounded and the Step B.1 LP attains its optimum. The same argument applies to Step B.2 for each destination $d$. For a lane $(o,d)$, constraints \labelcref{eq:stepb1_od,eq:stepb2_od} give $\sum_{m\in\mathcal{M}}p_{odmc}=F_{odc}=\sum_{u\in\mathcal{U}}a_{oduc}$, so $y_{odmuc}=p_{odmc}a_{oduc}/F_{odc}$ (or $y=0$ when $F_{odc}=0$) is feasible for Step B.3, whose feasible region is bounded by $0\le y_{odmuc}\le p_{odmc}$. Step B.3 therefore also attains its optimum. Every optimal solution is feasible and satisfies all equality constraints of its LP, so the identities follow by summation.

    For \labelcref{eq:prop1_od}, fix $(o,d)$ and sum \labelcref{eq:stepb3_sup} over $m\in\mathcal{M}$, which gives $\sum_{m\in\mathcal{M},u\in\mathcal{U}} y_{odmuc}=\sum_{m\in\mathcal{M}} p_{odmc}=F_{odc}$, where the last equality is the Step B.1 OD constraint \labelcref{eq:stepb1_od}. For \labelcref{eq:prop1_prod}, fix $(o,m)$ and sum \labelcref{eq:stepb3_sup} over $d\in\mathcal{O}$, which gives $\sum_{d\in\mathcal{O},u\in\mathcal{U}} y_{odmuc}=\sum_{d\in\mathcal{O}} p_{odmc}=P_{omc}$, where the last equality is the Step B.1 production constraint \labelcref{eq:stepb1_prod}. For \labelcref{eq:prop1_cons}, fix $(d,u)$ and sum the Step B.3 receiver constraint \labelcref{eq:stepb3_rec} over $o\in\mathcal{O}$, which gives $\sum_{o\in\mathcal{O},m\in\mathcal{M}} y_{odmuc}=\sum_{o\in\mathcal{O}} a_{oduc}=A_{duc}$, where the last equality is the Step B.2 consumption constraint \labelcref{eq:stepb2_cons}.

    The three identities use only the equality constraints, so they hold for any feasible solutions of the three LPs. The objective coefficients $W^{P}_{dmc}$, $W^{A}_{ouc}$, and $I_{muc}$ therefore affect only how tonnage is distributed among industry pairs and never the preserved margins.
\end{proof}

\Cref{prop:stepb_balance} states the guarantee under the exact-feasibility hypothesis. Departures from these identities in the reported results come only from the two mechanisms the hypothesis excludes: the Step B output threshold, which drops cells below 0.01 ton after the LPs are solved, and the margin rescaling applied to marginally infeasible sub-LPs, which perturbs $P_{omc}$ or $F_{odc}$ before solving so that the identities hold against the rescaled rather than the original targets.

\subsection{Step C: Establishment Commodity Allocation}

Step C converts county-NAICS commodity totals from Step B into establishment-level commodity capacities. In other words, Step C decides which and how much commodities are produced and consumed by each establishment.  Step C operates on the full establishment population available to the model, creating a large and heterogeneous set of potential suppliers and receivers. Assigning every compatible commodity in a county-NAICS group to every establishment would produce unrealistic commodity diversity and greatly increase the number of candidate records passed downstream. The diversity heuristic is therefore used to keep small establishments specialized while allowing larger establishments to handle a broader set of commodities.

Step C is run separately on the supplier and receiver sides. For a county-NAICS group $g$, the Step C variable $z_{ec}$ denotes the tons of commodity $c$ allocated to establishment $e\in\mathcal{N}_g$. Establishment capacity is a hard upper bound: $\sum_{c\in\mathcal{C}} z_{ec} \le Q_e$ for each establishment $e$.
The mass-balance identity for each commodity $c$ within group $g$ is:
\begin{align}
\sum_{e\in\mathcal{N}_g} z_{ec} + f_{gc} = \sum_{d\in\mathcal{O},u\in\mathcal{U}} y_{odmuc}, && \forall c \in \mathcal{C}, \text{$g=(o,m)$ for supplier side with $|\mathcal{N}_g|>1$}, o \in \mathcal{O}, m \in \mathcal{M} \label{eq:stepc_balance1} \\
\sum_{e\in\mathcal{N}_g} z_{ec} + f_{gc} = \sum_{o\in\mathcal{O},m\in\mathcal{M}} y_{odmuc}, && \forall c \in \mathcal{C}, \text{$g=(d,u)$ for receiver side with $|\mathcal{N}_g|>1$},  d \in \mathcal{O},  u \in \mathcal{U} 
\label{eq:stepc_balance2}
\end{align}
Here, $f_{gc}\ge 0$ is the unmet-target slack: any tons that Step B determined the group must produce or consume but that cannot be placed within the group's combined compatible capacity are carried forward as $f_{gc}$ rather than discarded silently.

Single- and multi-establishment groups deviate from the Step B targets in different ways. In a multi-establishment group, each commodity is filled only up to its residual need, so the group is never allocated more than its Step B target. Capacity that is not needed stays unused, and any target that compatible capacity cannot cover is carried as $f_{gc}$ in \labelcref{eq:stepc_balance1,eq:stepc_balance2}.

A single-establishment group has no peers to allocate among. Step C divides the establishment's capacity across its commodities in proportion to the Step B targets, without capping at those targets. Freight Generation sets the group's tons-per-employee rate so that its capacity equals its aggregate budget, which is also its Step B target, so the two normally agree. The two mechanisms noted in Step B can separate them: the output threshold lowers the target, and margin rescaling moves it either way. 
The capacity bound $\sum_{c} z_{ec} \le Q_e$ holds in both cases.

The implementation is a size-rank diversity heuristic followed by residual clearing. Larger firms typically have broader product scope~\citep{bernard_etal_2010_multiproduct}, so establishment capacity is used as a proxy for commodity diversity in the absence of more detailed data. Let $\phi_e\in[0,1]$ be the capacity rank of establishment $e$ within its county-NAICS group $g$ (smallest $=0$, largest $=1$), and let $Q^{\mathrm{ref}}$ be the side-specific national capacity at quantile $\eta_Q$. Combining relative rank with absolute capacity prevents a nationally small establishment from earning a high diversity score just because it is the largest in a small local group. This is crucial as there are a lot of counties in the U.S. that are very small in their economic impact for a given industry sector. If only relative ranking is used in these counties, the largest establishment in a small county producing 10 tons and the largest establishment in a large county producing 100,000 tons would yield the same number of possible commodities, which is not realistic. This is one feasible sparsification rule, not an estimated behavioral model, and any alternative probabilistic rules could substitute for it while keeping the algorithm intact.

The log-capacity score $\sigma_e$ and initial commodity count $K_e$ are computed as
\begin{align}
    \sigma_e &= \min\!\left(1,\;\frac{\log(1+Q_e)}{\log(1+Q^{\mathrm{ref}})}\right), \label{eq:stepc_abs_score}\\
    K_e &= \left\lfloor 1+\phi_e\,\sigma_e\,(K^{\max}_s-1) \right\rceil, \label{eq:stepc_k}
\end{align}
where $K^{\max}_s\in\{K_P^{\max},K_A^{\max}\}$ is the maximum number of distinct commodities an establishment may be assigned on that side. Values of $K_P^{\max}$, $K_A^{\max}$, and $\eta_Q$ are given in \Cref{tab:settings}. 
Each establishment picks the $K_e$ commodities with the largest remaining targets and divides its capacity in proportion to those targets, such that the establishment will produce or consume these selected commodities. However, there are cases where the selected targets run out before establishment's capacity is depleted, in such case another commodity is added to the establishment. Hence, some of the large establishments could have more than $K_P^{\max}$ or $K_A^{\max}$ which is plausible given that there are large establishments that deal with very diversified commodities such as large retailers, while the majority of establishments adhere to the upper bounds as reported in results. \Cref{alg:step_c} explains the procedure of Step C.

\begin{algorithm}[!htb]
\footnotesize
\caption{Step C sparse establishment-commodity allocation}\label{alg:step_c}
\KwIn{Step B NAICS-pair flows $y_{odmuc}$; establishment capacities $Q_e^P,Q_e^A$; parameters (\Cref{tab:settings}) $\eta_Q$} $K_P^{\max},K_A^{\max},\eta_Q,z^{\min}$, $Q^{\mathrm{ref}}$ the side-specific national capacity at quantile 

\KwOut{Sparse allocations $z_{ec}$ satisfying $\sum_{c\in\mathcal{C}}z_{ec}\le Q_e$; unmet targets $f_{gc}$ ($|\mathcal{N}_g|>1$) and signed deviations $k_{gc}$ ($|\mathcal{N}_g|=1$)}
\textbf{Local Variables}: $B_{gc}$ commodity target for group $g$ (tons of commodity $c$); $s\in\{P,A\}$ side indicator (supplier or receiver); $B_{gc}^s$ side-specific version of the group target $B_{gc}$; $\mathcal{C}_g$ commodities with positive target in group $g$; $\mathcal{S}_g$ evolving set of positive $(e,c)$ pairs within group $g$; $\widetilde z_{ec}$ provisional allocation before residual clearing; $b_c$ residual (unmet) tons of commodity $c$; $q_e$ residual capacity of establishment $e$; $\mathcal{A}_e$ commodities currently selected for establishment $e$; $B_e=\sum_{c\in\mathcal{A}_e}b_c$ their total residual need; $v_{ec}$ tons allocated in one inner-loop step; $k_{gc}$ signed deviation from the group target in a single-establishment group.

\ForEach{side $s\in\{P,A\}$}{
  Construct  $B_{gc}^{s}$ by aggregating Step B NAICS-pair flows over the opposite side\;
  \ForEach{county-NAICS group $g$ with positive targets}{
    \If{$|\mathcal{N}_g|=1$}{allocate the establishment's capacity among commodities in proportion to $B_{gc}^{s}$, record the signed deviation $k_{gc}\leftarrow z_{ec}-B^s_{gc}$, and continue\;}
    Set residual commodity needs $b_c\leftarrow B_{gc}^{s}$ for $c\in\mathcal{C}_g$ and sort $\mathcal{N}_g$ by descending $Q_e$\;
    Compute $\phi_e$, $\sigma_e$, and $K_e$ from \Cref{eq:stepc_abs_score,eq:stepc_k}, using $K^{\max}_s\in\{K_P^{\max},K_A^{\max}\}$ and the side-specific $Q^{\mathrm{ref}}$\;
    Initialize $\mathcal{S}_g\leftarrow\varnothing$ and provisional allocations $\widetilde z_{ec}\leftarrow0$\;
    \ForEach{$e\in\mathcal{N}_g$ in descending capacity order}{
      Set residual capacity $q_e\leftarrow Q_e$ and select the $K_e$ commodities with largest positive $b_c$\;
      \While{$q_e>z^{\min}\ \land\ \sum_{c\in\mathcal{C}_g}b_c>z^{\min}$}{
        \If{no selected commodity has $b_c>z^{\min}$}{add the unselected commodity with largest $b_c$ to the selected set\;}
        Set $\mathcal{A}_e\leftarrow\{c:c\text{ is selected},\ b_c>z^{\min}\}$ and $B_e\leftarrow\sum_{c\in\mathcal{A}_e}b_c$\;
        \ForEach{$c\in\mathcal{A}_e$}{set $v_{ec}\leftarrow\min\{q_e(b_c/B_e),b_c,q_e\}$; add $v_{ec}$ to $\widetilde z_{ec}$; reduce $b_c$ and $q_e$ by $v_{ec}$; add positive $(e,c)$ to $\mathcal{S}_g$\;}
      }
    }
    Fill remaining commodity targets first on existing allocations and then, when necessary, by adding establishment-commodity allocation with positive residual capacity\;
    Set $f_{gc}$ to any target that remains after compatible capacity is exhausted\;
    Set $z_{ec}\leftarrow\widetilde z_{ec}$ for $(e,c)\in\mathcal{S}_g$; remove $z_{ec}\le z^{\min}$; return the retained allocations with $f_{gc}$ and $k_{gc}$\;
  }
}
\end{algorithm}

\subsection{Step D: Lane Partitioning}

Step D is a candidate-generation and decomposition step. Without it, Step E would face the full supplier-by-receiver cross-product within each pair of origin and destination county-NAICS-commodity groups, at the trillion-variable scale noted earlier. Step D reduces this space by assigning each establishment's commodity capacity to a subset of OD lanes before final matching occurs. The supplier and receiver sides are partitioned separately because Step E still needs to match suppliers and receivers within each OD-commodity block.

The Step D lane targets are aggregates of the Step B output:
\begin{align}
    T^{P}_{odmc}=\sum_{u\in\mathcal{U}} y_{odmuc},\qquad
    T^{A}_{oduc}=\sum_{m\in\mathcal{M}} y_{odmuc}.
    \label{eq:stepd_targets}
\end{align}
Let $o_i$ and $m_i$ denote supplier's county and NAICS code, and let $d_j$ and $u_j$ be receiver's county and NAICS code, respectively. For a supplier establishment $i$ in county $o$ with NAICS $m$, and a receiver establishment $j$ in county $d$ with NAICS $u$, the Step D variables $h^P_{iodc}$ and $h^A_{jodc}$ satisfy (before thresholding)
\begin{align}
    \sum_{i:o_i=o,\,m_i=m} h^P_{iodc} &= T^P_{odmc} \qquad \forall (o\in\mathcal{O},d\in\mathcal{O},m\in\mathcal{M},c\in\mathcal{C}), \label{eq:stepd_target_p}\\
    \sum_{j:d_j=d,\,u_j=u} h^A_{jodc} &= T^A_{oduc} \qquad \forall (o\in\mathcal{O},d\in\mathcal{O},u\in\mathcal{U},c\in\mathcal{C}). \label{eq:stepd_target_a}
\end{align}

The partitioning algorithm is a chunk-based stochastic heuristic, since dividing an establishment's capacity into smaller chunks (when capacity exceeds the chunk size) and assigning them sequentially allows for realistic diversity, rather than lanes being served by only one establishment. Establishments are processed from small to large, so that large establishments do not dominate lanes and leave small establishments with only the leftovers. The heuristic also utilizes different distance decay parameters based on establishment size, reflecting the tendency of smaller establishments to buy and sell locally while larger establishments trade with more distant partners. However, the heuristic is stochastic and does not strictly enforce this behavior, so it still allows smaller establishments to trade with more distant locations, and vice versa, with lower probability.

Reusing the within-group capacity rank $\phi_e\in[0,1]$ from Step C, the distance-decay parameter is
\begin{align}
    \beta_e = \beta^{\mathrm{small}}(1-\phi_e)+\beta^{\mathrm{large}}\phi_e,
    \label{eq:stepd_beta}
\end{align}
with $\beta^{\mathrm{small}}>\beta^{\mathrm{large}}$. For a candidate lane $l=(o,d,c)$ with side-specific residual target $\ell_l$ and county-pair distance $D_{od}$, the sampling weight is
\begin{align}
    \omega_{el}=\ell_l\exp(-\beta_e\,D_{od}).
    \label{eq:stepd_lane_weight}
\end{align}
The amount assigned in a single draw is $\min\{\Delta,\,q_e,\,\ell_l\}$, where $\Delta$ is the chunk size, $q_e$ is the establishment's remaining commodity capacity, and $\ell_l$ is the remaining side-specific target on the drawn lane. Duplicate establishment-lane records are aggregated before output, i.e., establishments who have multiple chunks assigned to the same lane. \Cref{alg:step_d} describes the full procedure. Because the drawn lane fixes the county pair, Step D is the only stage (after Step A calibration's influence) at which distance influences which establishments end up matched to one another. The exponential deterrence in \labelcref{eq:stepd_lane_weight} therefore carries the framework's entire representation of spatial friction in supplier choice, and $\beta^{\mathrm{small}}$ and $\beta^{\mathrm{large}}$ are imposed rather than estimated, which is why \Cref{sec:sensitivity} examines them directly.

\begin{algorithm}[!htb]
\footnotesize
\caption{Step D distance-sensitive partitioning of establishment capacity among OD lanes}\label{alg:step_d}
\KwIn{Step C allocations $z_{ec}$; supplier lane targets $T^P_{odmc}$; receiver lane targets $T^A_{oduc}$; distances $D_{od}$; parameters $\Delta,\beta^{\mathrm{small}},\beta^{\mathrm{large}},z^{\min}$ (\Cref{tab:settings})}
\KwOut{Supplier allocations $h^P_{iodc}$; receiver allocations $h^A_{jodc}$; residual lane diagnostics}
\textbf{Local Variables:} $s\in\{P,A\}$ side indicator; $\mathcal{L}_g$ candidate lanes for group $g$; $\mathcal{L}_e^+$ subset of $\mathcal{L}_g$ still having positive residual target during establishment $e$'s draws; $q_e$ residual capacity of establishment $e$; $\ell_l$ residual target of lane $l$; $l^*$ lane drawn in the current step; $v$ tons committed in that draw.

\ForEach{side $s\in\{P,A\}$ and county-NAICS-commodity group $g$}{
  Let $\mathcal{N}_g$ be establishments with $z_{ec}>0$ and $\mathcal{L}_g$ be compatible positive Step B lanes\;
  Set establishment residuals $q_e\leftarrow z_{ec}$ and lane residuals $\ell_l$ from the side-specific Step D target ($T^P_{odmc}$ on the supplier side, $T^A_{oduc}$ on the receiver side)\;
  Rank establishments by total side capacity, compute $\phi_e$, and set $\beta_e\leftarrow\beta^{\mathrm{small}}(1-\phi_e)+\beta^{\mathrm{large}}\phi_e$\;
  \ForEach{$e\in\mathcal{N}_g$ in ascending capacity order}{
    \While{$q_e>z^{\min}\ \land\ \max_l\ell_l>z^{\min}$}{
      Define active lanes $\mathcal{L}_e^+=\{l\in\mathcal{L}_g:\ell_l>z^{\min}\}$\;
      \ForEach{$l=(o,d,c)\in\mathcal{L}_e^+$}{set $\omega_{el}\leftarrow\ell_l\exp(-\beta_eD_{od})$\;}
      \If{$\sum_l\omega_{el}=0$}{remove distance decay and set $\omega_{el}\leftarrow\ell_l$ for active lanes\;}
      Draw lane $l^*$ with probability $\Pr(l^*\mid e)=\omega_{el^*}/\sum_l\omega_{el}$\;
      Set $v\leftarrow\min\{\Delta,q_e,\ell_{l^*}\}$ and append $(e,l^*,v)$\;
      Update $q_e\leftarrow q_e-v$ and $\ell_{l^*}\leftarrow\ell_{l^*}-v$\;
    }
    \If{$\sum_l\ell_l\le z^{\min}$}{break\;}
  }
  Aggregate repeated $(e,l)$ draws to obtain the side-specific allocation ($h^P_{iodc}$ or $h^A_{jodc}$) and record residual $\sum_{l:\ell_l>z^{\min}}\ell_l$\;
}
\end{algorithm}

\subsection{Step E: Final Supplier-Receiver Matching}
Step E is the final step of this framework that constructs final establishment-to-establishment trade pairs. The matching unit is one OD-commodity block, i.e., the set of allowed supplier-receiver edges within a single lane $(o,d,c)$. All quantities in the formulation below are conditional on this fixed block, so the $(o,d,c)$ superscript is suppressed for readability. Let $\mathcal{I}_{odc}$ be the supplier establishments assigned by Step D, $\mathcal{J}_{odc}$ be the receiver establishments assigned by Step D, and $\mathcal{K}_{odc}$ be the NAICS-pair targets retained by Step B. The allowed edge set is $\mathcal{E}_{odc}=\{(i,j): i\in\mathcal{I}_{odc},\; j\in\mathcal{J}_{odc},\; (m_i,u_j)\in\mathcal{K}_{odc}\}$,
where $m_i$ and $u_j$ are the supplier and receiver NAICS codes.

In a $1\times1$ block, the only supplier is linked to the only receiver. In a $1\times N$ block, the single supplier's flow is distributed according to the receiver lane quantities already assigned by Step D, while in an $N\times1$ block, the single receiver is supplied according to the supplier lane quantities. These cases require no additional choice among competing pairs and are therefore assembled directly. This direct allocation is conditional on the establishments and quantities selected upstream and does not imply that creation of the block was deterministic. For such cases, a supplier or a receiver is shipping or receiving goods from a small block, i.e., the commodity tonnage in this county for the chosen supplier and receiver NAICS is very small, considering also the disaggregated 4-digit level of the chosen NAICS, all of which combined would yield small targets in some instances.

In an $N\times M$ block, by contrast, the supplier and receiver marginals do not uniquely identify bilateral relationships, because many different pairwise flow matrices could satisfy the same totals. The LP selects among the eligible supplier-receiver edges while jointly reconciling supplier quantities, receiver quantities, and Step B producer-consumer NAICS targets. Let $x_{ij}\ge 0$ denote tons from supplier $i$ to receiver $j$, let $P_i$ and $A_j$ denote Step D supplier and receiver lane tons, and let $T_{mu}$ denote the Step B NAICS-pair target. Let $q_{ij}$ be soft upper-bound slack. Variables $s_i^+$, $r_j^+$, and $n_{mu}^+$ represent shortages, while the corresponding minus variables represent excess. The size-similarity score is $S_{ij}=1-|\psi_i-\psi_j|$,
where $\psi_i$ and $\psi_j$ are ranks of Step D lane tons within the block. The score assumes that establishments of similar relative scale are more likely to trade, discouraging cases in which a very small supplier serves a disproportionately large receiver. This is a preference rather than a constraint and can be relaxed or omitted when size similarity is not an appropriate assumption. The model Gurobi implementation uses a hierarchical objective:
\begin{align}
    \Phi_1 &= \sum_i(s_i^+ + s_i^-)+\sum_j(r_j^+ + r_j^-)
    +\sum_{m,u}(n_{mu}^+ + n_{mu}^-),~
    \Phi_2 = \sum_{i,j}q_{ij},~
    \Phi_3 = -\sum_{i,j}S_{ij}x_{ij},\nonumber\\
    \min_{\mathrm{lex}}&(\Phi_1,\Phi_2,\Phi_3).
\end{align}
The three deviation components in $\Phi_1$ are separate Gurobi objectives with equal weight and a priority above the two terms that follow, where $\Phi_2$ has priority 4 and $\Phi_3$ has priority 3. Objectives are minimized in priority order, so $\Phi_2$ is minimized subject to $\Phi_1$ holding at its optimal value, and $\Phi_3$ subject to both. The model constraints are defined as 
\begin{align}
    \sum_{j:(i,j)\in\mathcal{E}_{odc}}x_{ij}+s_i^+-s_i^- &= P_i && \forall i\in\mathcal{I}_{odc},
    \label{eq:stepe_supplier}\\
    \sum_{i:(i,j)\in\mathcal{E}_{odc}}x_{ij}+r_j^+-r_j^- &= A_j && \forall j\in\mathcal{J}_{odc},
    \label{eq:stepe_receiver}\\
    \sum_{i:m_i=m}\sum_{j:u_j=u}x_{ij}+n_{mu}^+-n_{mu}^- &= T_{mu} && \forall (m,u)\in\mathcal{K}_{odc},
    \label{eq:stepe_naics}\\
    x_{ij}-q_{ij} &\le U && \forall (i,j)\in\mathcal{E}_{odc},
    \label{eq:stepe_upper}\\
    x_{ij},q_{ij},s_i^+,s_i^-,r_j^+,r_j^-,n_{mu}^+,n_{mu}^- &\ge 0.
    \label{eq:stepe_nonneg}
\end{align}
Constraints \labelcref{eq:stepe_supplier,eq:stepe_receiver} define soft supplier and receiver balances, with positive and negative deviations recording shortages and excesses. Constraint \labelcref{eq:stepe_naics} similarly measures deviation from each Step B NAICS-pair target. Constraint \labelcref{eq:stepe_upper} permits a trade flow to exceed the soft upper bound only through slack $q_{ij}$, and constraint \labelcref{eq:stepe_nonneg} defines the variable domains. The upper bound is used to avoid assigning very sparse and large flows where large receivers end up having only one large supplier.
The soft trade pair upper bound $U$ is reported in \Cref{tab:settings}, and each LP is given a solver time limit of 300 seconds per objective-priority pass. Since the OD-commodity blocks are independent, they can be solved in parallel. 

The objective carries no transportation-cost term, which is justified under the county-pair distance convention used throughout. Every edge in $\mathcal{E}_{odc}$ joins a supplier in origin county $o$ to a receiver in destination county $d$, so all edges in a block carry the same distance $D_{od}$, and a cost term would collapse to the block ton-miles $D_{od}\sum_{(i,j)\in\mathcal{E}_{odc}}x_{ij}$, which is proportional to transportation cost at any constant per-ton-mile rate. The supplier and receiver balances \labelcref{eq:stepe_supplier,eq:stepe_receiver} already pin the block total once $\Phi_1$ attains its optimal value, so that expression is constant over the remaining feasible set and cannot separate one bilateral allocation from another. Transportation cost is therefore not omitted from Step E as a modeling preference. It is non-identifying at this stage. Distance acts earlier, in Step D, where the lane, and hence $D_{od}$, is chosen. County distances were used to reduce the computational requirements given the national scale of the model. If computational time is not a constraint, adding a higher-resolution distance, that is, the distance between actual establishment locations rather than county-to-county distance, should be trivial without impacting the rest of the model formulation.

The national implementation also includes computational safeguards. The product of supplier and receiver counts is used as a Cartesian edge-count estimate. Blocks above 30 million estimated edges are partitioned by receiver subsets and solved sequentially. NAICS targets are apportioned by each subset's share of remaining receiver tons, and supplier and target residuals are updated after each solve. This is a heuristic approximation to the unpartitioned LP and can leave residual tons. However, blocks with such large number of edges are very limited in number, and the residuals are very minor as reported in results.

\begin{proposition}[Step E feasibility and solvability]\label[prop]{prop:stepe_feasibility}
    For every OD-commodity block $(o,d,c)$, the Step E LP defined by \labelcref{eq:stepe_supplier,eq:stepe_receiver,eq:stepe_naics,eq:stepe_upper,eq:stepe_nonneg} is feasible and admits a lexicographic optimum of $(\Phi_1,\Phi_2,\Phi_3)$, regardless of the values of $P_i$, $A_j$, and $T_{mu}$, the soft upper bound $U\ge 0$, the edge set $\mathcal{E}_{odc}$, or the NAICS-pair target set $\mathcal{K}_{odc}$.
\end{proposition}

\begin{proof}
    Fix a block $(o,d,c)$ and construct the candidate point
    \begin{align*}
        x_{ij}=q_{ij}=0 \quad \forall (i,j)\in\mathcal{E}_{odc},\qquad
        s_i^+=\max\{P_i,0\},\quad s_i^-=\max\{-P_i,0\},
    \end{align*}
    with $r_j^+$, $r_j^-$, $n_{mu}^+$, and $n_{mu}^-$ defined in the same way from $A_j$ and $T_{mu}$. All variables are nonnegative, so the candidate point satisfies \labelcref{eq:stepe_nonneg}. Since $\max\{b,0\}-\max\{-b,0\}=b$ for any real $b$, the balance constraints \labelcref{eq:stepe_supplier,eq:stepe_receiver,eq:stepe_naics} hold for every $i\in\mathcal{I}_{odc}$, $j\in\mathcal{J}_{odc}$, and $(m,u)\in\mathcal{K}_{odc}$. The soft upper bound \labelcref{eq:stepe_upper} reduces to $0\le U$. Hence the candidate point is feasible, and the feasible region is nonempty for every block.

    The feasible region is a nonempty polyhedron on which the linear function $\Phi_1$ is bounded below by zero, so $\Phi_1$ attains its minimum $\Phi_1^*$. On the nonempty face where $\Phi_1=\Phi_1^*$, the linear function $\Phi_2\ge 0$ likewise attains its minimum $\Phi_2^*$. On the set where $\Phi_1=\Phi_1^*$ and $\Phi_2=\Phi_2^*$, every deviation variable is at most $\Phi_1^*$, every $q_{ij}$ is at most $\Phi_2^*$, and summing \labelcref{eq:stepe_supplier} over $i\in\mathcal{I}_{odc}$ gives
    \begin{align*}
        \sum_{(i,j)\in\mathcal{E}_{odc}}x_{ij}=\sum_{i\in\mathcal{I}_{odc}}\big(P_i-s_i^++s_i^-\big)\le\sum_{i\in\mathcal{I}_{odc}}P_i+\Phi_1^*.
    \end{align*}
    This set is therefore nonempty, closed, and bounded, so the linear function $\Phi_3$ attains its minimum on it. Any such minimizer is a lexicographic optimum, and every block consequently admits one.
\end{proof}

The argument in \cref{prop:stepe_feasibility} holds independently of whether the supplier, receiver, and NAICS-pair marginals are mutually consistent, since the deviation variables absorb any mismatch. The soft-constraint design therefore shifts any mismatch between Step D lane tons and Step B NAICS-pair targets into the deviation variables, which the hierarchical objective then minimizes. Reported deviations are an outcome of optimization rather than a symptom of an ill-posed model. No block is ever rejected as infeasible, and the unresolved tonnage reported in \Cref{sec:results} stems from the solver time limit rather than from an empty feasible region.

\section{Data}\label{sec:data}

The framework combines national freight, economic, geographic, and establishment data. FAF version 5 (FAF5) provides commodity flows and value-per-ton factors~\citep{bts_faf5}. The 2022 CFS public use file provides shipment weights, expansion factors, Standard Classification of Transported Goods (SCTG) commodity codes, and shipping distances~\citep{census_cfs_2022}. BEA Use tables provide producer-consumer monetary relationships. A synthetic establishment output of POLARIS provides synthesized establishment location, NAICS classification, employment, and wages.

Following the commodity aggregation used by \citet{pourabdollahi_2017}, the framework combines SCTG codes into 15 groups: (1) Food and Agriculture Products, (2) Mining Products, (3) Petroleum Products, (4) Chemical and Pharmaceutical Products, (5) Wood Products, (6) Paper Products, (7) Nonmetallic Mineral Products, (8) Metal and Machinery Products, (9) Electronic, Electrical, and Precision Equipment, (10) Motorized Vehicles and Transportation Equipment, (11) Household and Office Furniture, (12) Plastic, Rubber, and Miscellaneous Products, (13) Textiles and Leather Products, (14) Waste and Scrap, and (15) Mixed and Unknown Freight.

The reported application uses 4-digit NAICS producer and consumer sectors and includes establishments with positive production or consumption capacity after FG. The final establishment population comprises 10,124,409 establishments, synthesized in POLARIS from preprocessed Quarterly Census of Employment and Wages data \citep{bls_qcew}.

It should be highlighted that these data are framework inputs and calibration targets, not independent validation observations, because establishment-to-establishment trade tonnage is not observed in any public dataset. The Carload Waybill Sample covers rail movements only~\citep{stb_waybill_sample}, and the CFS does not identify the establishments at both ends of a shipment. The strongest feasible check is therefore whether the constructed trade pairs reproduce the aggregate observed margins.

\Cref{tab:settings} reports the main behavioral framework parameters. Numerical tolerances, iteration limits, and output thresholds are stated with the step they belong to in \Cref{sec:method}. Step B uses the open-source HiGHS solver. Step E uses Gurobi 12.0.3 because the many-to-many formulation benefits from hierarchical objectives and incumbent recovery under a time limit. All computations were performed on a node in a computing cluster equipped with two 64-core AMD EPYC 7713 processors (2.00 GHz, 128 cores total) and 256 GB of RAM. The end-to-end pipeline, including input loading, modeling, final assembly, and diagnostics, required around 14.4 hours. Step E many-to-many matching accounted for 11.5 hours, compared with 2.3 hours for Step B, 26 minutes for Step D, and 4 minutes for Step C.

\begin{table}[!htbp]
\footnotesize
\caption{Main national parameters.}\label{tab:settings}
\centering
\begin{tabular}{@{}ll@{}}
\toprule
\textbf{Parameter} & \textbf{Value} \\
\midrule
Step C initial commodity targets ($K_P^{\max},K_A^{\max}$) & 2 supplier commodities, 3 receiver commodities \\
Step C capacity-reference quantile ($\eta_Q$) & 0.90 (applied separately by side) \\
Step D assignment chunk size ($\Delta$) & 10,000 tons \\
Step D distance-decay coefficients ($\beta^{\mathrm{small}},\beta^{\mathrm{large}}$) & 0.05; 0.005 \\
Step C and Step D output threshold ($z^{\min}$) & 0.001 ton \\
Step E soft trade pair upper bound ($U$) & 36,500 annual tons per trade pair \\
\bottomrule
\end{tabular}
\end{table}

The baseline values in \Cref{tab:settings} are modeling controls rather than statistically estimated behavioral coefficients. The Step C limits and reference quantile impose sparse commodity portfolios while allowing larger establishments greater diversity. The Step D decay coefficients impose a monotonic size-distance gradient, and the 10,000-ton chunk limits the amount committed in one stochastic draw. Both are examined in the sensitivity analysis. The soft upper bound, 36,500 annual tons, corresponds to approximately 100 tons per day, avoiding unusually concentrated bilateral flows without making the LP infeasible. Note that all weight units are in metric tons.

\section{Results}\label{sec:results}
This section reports what the framework produces when run at national scale. It first checks that each stage holds the controls it is given, then examines the shipping distances that emerge from the lane assignment, and finally describes the structure of the resulting trade pairs. All quantities are internal to the model, since no establishment-level trade pair data exist against which to validate them.

\subsection{Flow Fitting and Establishment Allocation}

Step A runs separately for each commodity, and the fifteen commodities are independent. The deterrence fit terminated in 38 to 200 outer updates. Five commodities (2, 6, 9, 11, 13) reached the update cap while still improving, so their reported errors are upper bounds. County production, county attraction, and FAF zonal flows are met to within $10^{-8}$ relative error for fourteen of the fifteen commodity groups. Commodity 14 reaches $9.7\times10^{-7}$, stopping on the balancing-pass limit rather than the tolerance, which corresponds to roughly 650 tons out of its 674 million tons.

\begin{figure}[!htbp]
    \centering
    \includegraphics[width=0.8\linewidth]{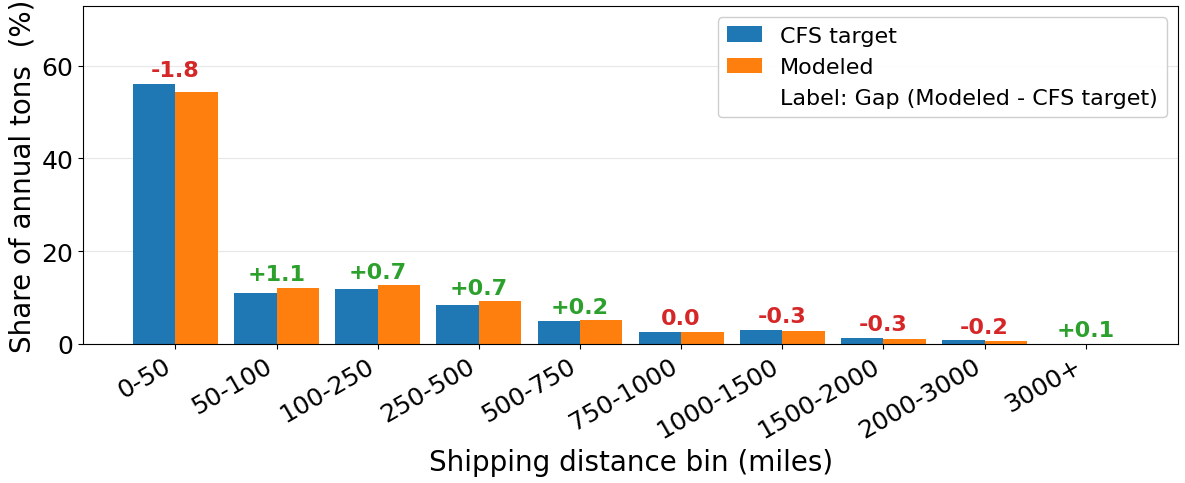}
    \caption{Modeled and CFS target shipping-distance distributions across all commodity groups.}
    \label{fig:step_a_distance_fit}
\end{figure}

\Cref{fig:step_a_distance_fit} compares the modeled shipping-distance distribution with the CFS target after aggregating all commodity groups. The modeled distribution closely follows the target: the largest difference is 1.8 percentage points in the 0-50 mile bin, which carries 54.3\% of modeled tonnage and 56.1\% of target tonnage. The pooled absolute error across the ten bins is 5.44\% of tons. Some residual difference is expected, since Step A holds FAF commodity totals as hard controls while the CFS target covers a narrower set of shipments.

Step B assigned 12.775 billion metric tons across 54.43 million OD-NAICS-pair records. Note that these tonnages correspond to domestic trade volumes excluding flows transported by the pipeline mode. The aggregate difference from the OD controls was 0.0003\% of assigned tonnage. Once filtering and output thresholds are applied, the staged LPs reproduce the aggregate OD controls closely.

Step C preserved that total on both the supplier and receiver sides without exceeding any establishment-level capacity. Deviations from the Step B group targets stayed below 0.0032\% of assigned tonnage on each side. Most were small excesses in single-establishment county-NAICS groups, where capacity is allocated without capping at the Step B target. On average, suppliers ended up with 1.35 commodities and receivers with 1.89. The 95th percentiles were 2 and 3 commodities, which correspond to the baseline values reported in \Cref{tab:settings}.

\subsection{Lane Locality}

\begin{figure}[!htbp]
    \centering
    \includegraphics[width=0.49\linewidth]{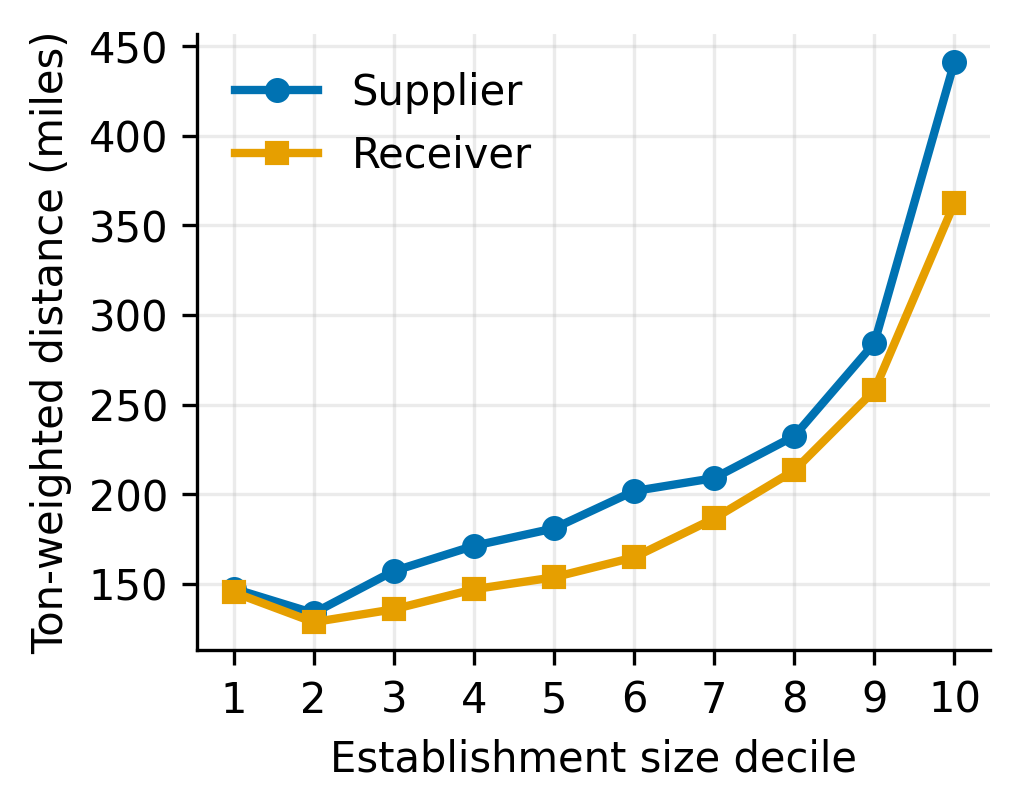}
    \caption{Ton-weighted assigned distance by within-group establishment-size decile.}
    \label{fig:size_distance}
\end{figure}

Step D carried the same total onto OD lanes after rescaling the Step C allocations. The ton-weighted mean distance came out at 181.1 miles on both sides. About 66.4\% of assigned tons stay within 100 miles and 88.4\% stay within 500 miles. \Cref{fig:size_distance} shows the size-distance pattern the heuristic was designed to produce. The mean assigned distance rises from 147.4 miles in the smallest supplier decile to 441.0 miles in the largest, and from 145.3 to 362.4 miles on the receiver side. The heuristic reproduces the intended size-distance
behavior, where small establishments serve nearby lanes, and the larger ones absorb the long-distance flow.

\subsection{Final Trade-Pair Structure}

The final output has 82,550,208 unique supplier-receiver-commodity trade pairs, more than 56\% of them exceeding one ton. These pairs carry 12.761 billion annual tons, the 14-million-ton shortfall against Step D coming from the single unsolved Step E block discussed below. \Cref{tab:trade_categories} 
show the composition by block category. Many-to-many blocks carry 9.566 billion tons, or 75.0\% of the final tonnage. The many-to-one category has 13.82 million records, but it has the lowest median annual demand. The results show that most of the tonnage goes through Step E optimization, and only 25\% of the tonnage is matched to suppliers by the Step D heuristics, which are dominated by smaller establishments and small trade volumes.

\begin{table}[!htbp]
 \centering
\footnotesize
\caption{Final trade pair categories for the 4-digit NAICS baseline.}\label{tab:trade_categories}
\begin{tabular}{lrrrr}
\toprule
\textbf{Category} & \textbf{Trade pairs} & \textbf{Pairs $>1$ ton} & \textbf{Billion tons} & \textbf{Median tons} \\
\midrule
1$\times$1 & 30,209,282 & 15,663,642 & 0.858 & 1.11 \\
1$\times$N & 17,870,808 & 12,282,850 & 2.027 & 6.09 \\
N$\times$1 & 13,821,261 & 3,138,255 & 0.309 & 0.12 \\
N$\times$M & 20,648,857 & 15,703,936 & 9.566 & 21.15 \\
\midrule
Total & 82,550,208 & 46,788,683 & 12.76 & - \\
\bottomrule
\end{tabular} 
\end{table}

Step E processed 536,773 many-to-many blocks with a total target of 9.58 billion tons. Two oversized blocks were partitioned by receiver subsets and matched their expected totals within numerical tolerance. Of the remaining 536,771 blocks, 536,770 were solved successfully, while one reached the time limit without a feasible incumbent. This single failed block accounted for nearly all of the 14.20-million-ton residual, equivalent to 0.148\% of the many-to-many target. Ensuring a flow closure downstream could be achieved by, increasing the solver time limit, portioning the block, or assigning the residual through a clearing procedure.

The 36,500-ton soft upper bound was exceeded by 6,217 trade pairs, about 0.008\% of the total. Those pairs carry 5.55\% of final tonnage. The excesses occur where establishment capacities and lane targets force large bilateral flows. In such cases, the slack formulation records them instead of making the LP infeasible.

For trade relationships above one ton, each receiver establishment sourced a given commodity from 2.73 distinct supplier establishments on average, and 4.62 distinct suppliers across all commodities. The maximum was 9,323 suppliers for one receiver-commodity combination, aggregated across all origin counties and compatible supplier industries. The highest counts arise in large many-to-many blocks where a single high-tonnage receiver draws from many origin counties. 

\begin{figure}[!htbp]
    \centering
    \includegraphics[width=0.90\linewidth]{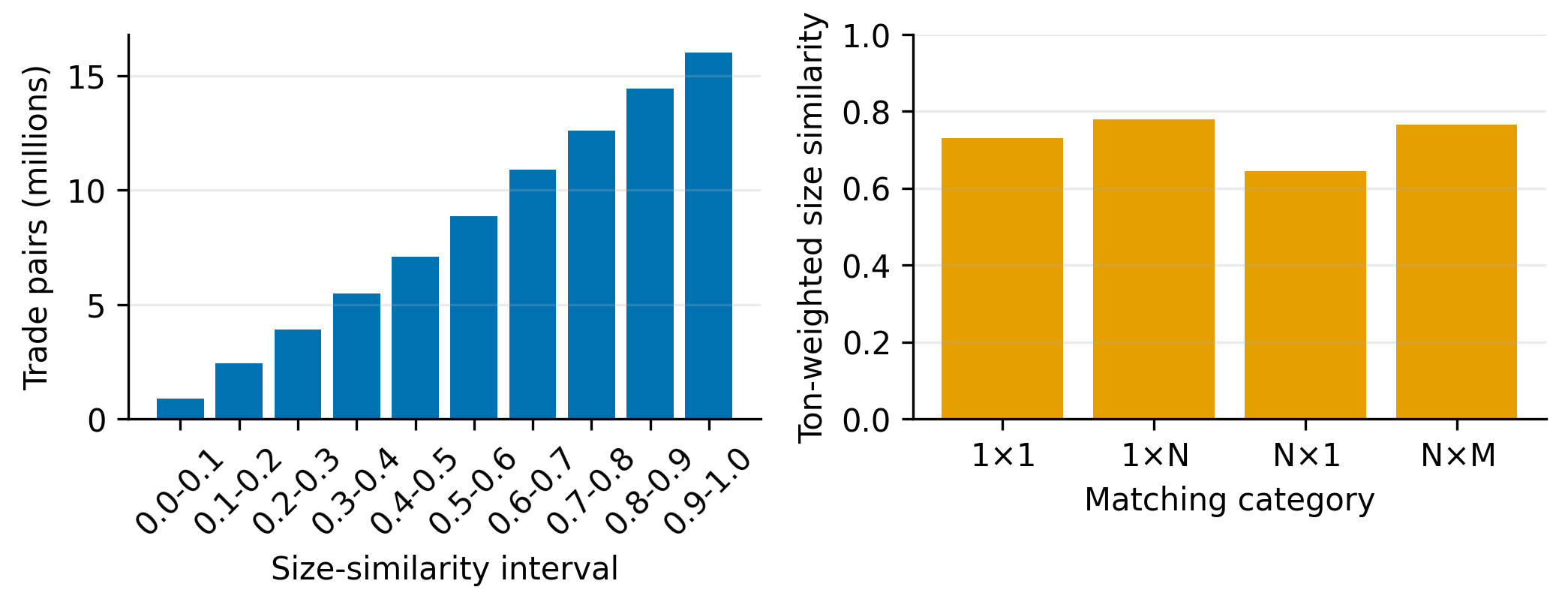}
    \caption{Final trade pair size similarity by interval and matching category.}
    \label{fig:size_similarity}
\end{figure}

The ton-weighted average size similarity in many-to-many blocks came out at 0.765. Across all categories, 53.9\% of tonnage sits in pairs with similarity of at least 0.8. \Cref{fig:size_similarity} shows the distribution and the category averages. One-to-many pairs have the highest average (0.778), and many-to-one pairs the lowest (0.644). Neither comes from the LP, so similarity in these categories reflects the establishment mix the earlier steps produced rather than the objective. In the one-to-one and one-to-many blocks that mix is dominated by small suppliers and receivers, so similarity is already high before Step E. The many-to-many blocks reach a comparable 0.765 through the similarity term in the objective instead.

\begin{figure*}[!htbp]
    \centering
    \begin{subfigure}[t]{0.49\textwidth}
        \centering
        \includegraphics[width=\textwidth]{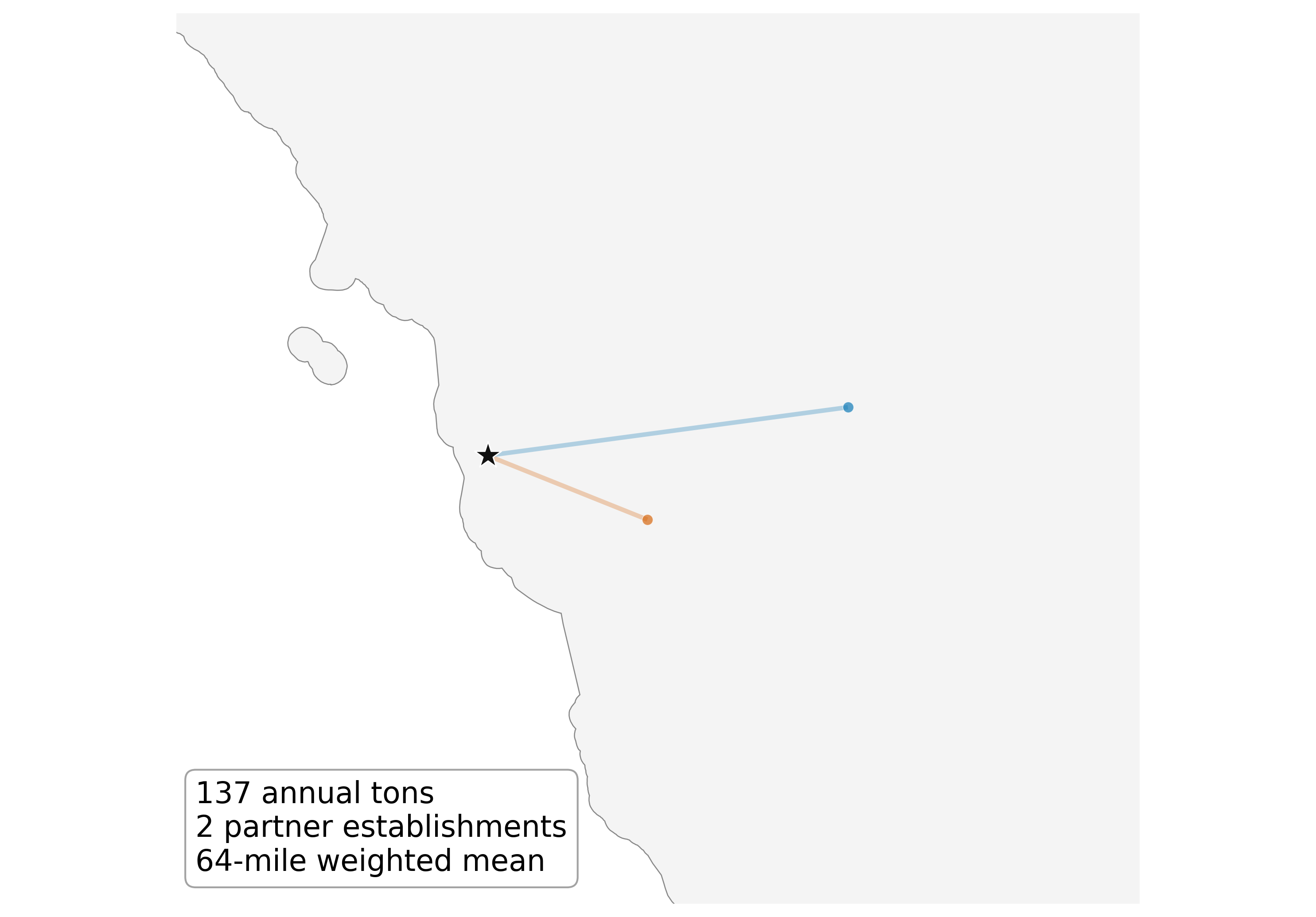}
        \caption{Small food-service establishment in San Mateo County, CA}
        \label{fig:establishment_network_small}
    \end{subfigure}
    \hfill
    \begin{subfigure}[t]{0.49\textwidth}
        \centering
        \includegraphics[width=\textwidth]{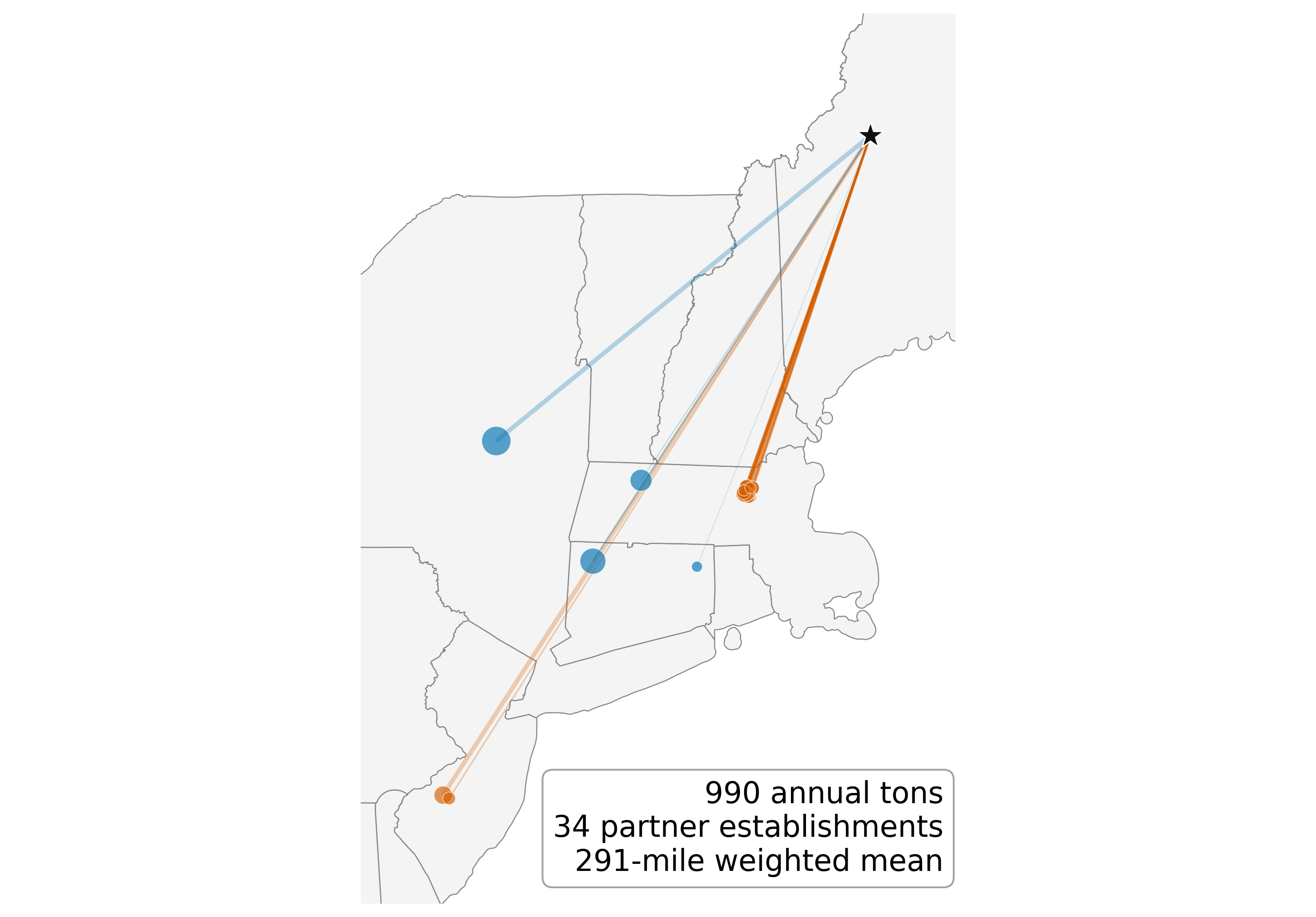}
        \caption{Mid-sized agriculture establishment in Somerset County, ME}
        \label{fig:establishment_network_medium}
    \end{subfigure}
    \vspace{1pt}
    \begin{subfigure}[t]{0.49\textwidth}
        \centering
        \includegraphics[width=\textwidth]{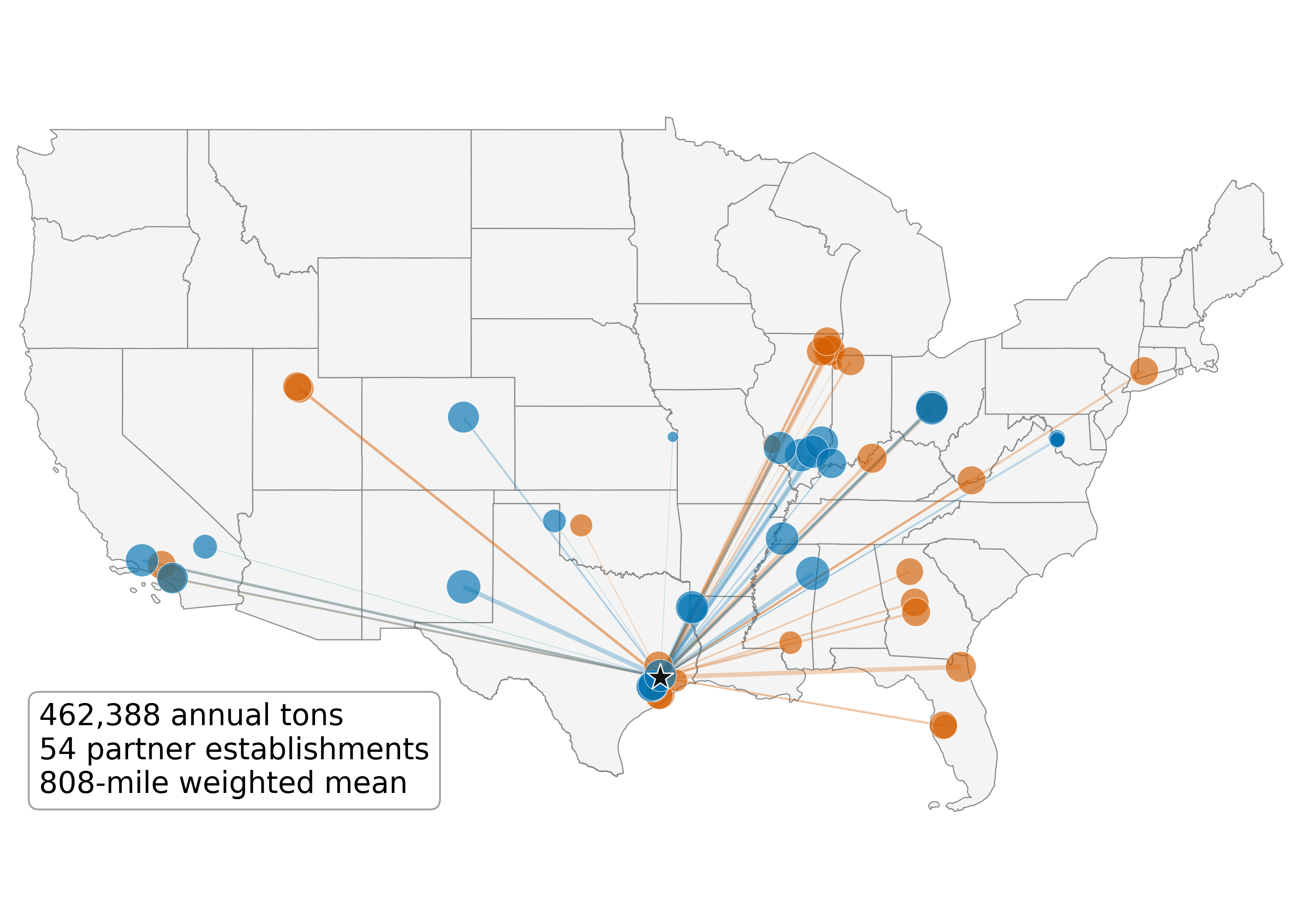}
        \caption{Large oil and gas extraction establishment in Harris County, TX}
        \label{fig:establishment_network_large}
    \end{subfigure}
    \vspace{1pt}
    \includegraphics[width=0.70\textwidth]{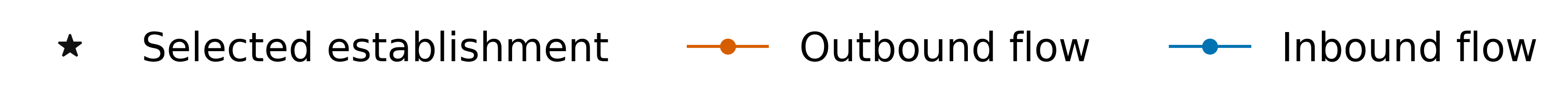}
    \caption{Baseline trade networks for three example establishments}
    \label{fig:establishment_network_examples}
\end{figure*}

As a demonstration of the framework results, 
\Cref{fig:establishment_network_examples} shows three example establishments drawn from the baseline output, one at each end of the size distribution and one in the middle. In \Cref{fig:establishment_network_small}, a small food-service establishment 
in San Mateo County, California, has two trade links carrying 137 tons per year with a ton-weighted distance of 64 miles. This is a local reach consistent with what Step D's distance decay assigns to the smallest establishments. In \Cref{fig:establishment_network_medium}, a mid-sized agricultural establishment 
in Somerset County, Maine, has 34 trade links carrying 990 tons per year with a ton-weighted distance of 291 miles, and most of its tonnage stays within a Northeast regional footprint (Massachusetts, New Jersey, New York, and Connecticut). In \Cref{fig:establishment_network_large}, a large oil and gas extraction establishment 
in Harris County, Texas, has 54 trade links carrying 462,388 tons per year with a ton-weighted distance of 808 miles, and its top receiving states span Illinois, Florida, Ohio, Texas, and California, yielding a national reach.

Taken together, these results show that the staged framework reproduces the principal OD, production, and attraction controls with small residuals, respects establishment-capacity constraints, and generates the intended relationship between establishment size and market reach. 

\section{Sensitivity Analysis}\label{sec:sensitivity}

A one-factor-at-a-time sensitivity analysis looked at three assumptions that most directly affect establishment's commodity diversity, lane assignment, and the size of the final matching problem. Each experiment changed one parameter and held all others at their baseline settings, producing seven runs (baseline plus two alternatives per parameter changed). All seven runs used the same seed value to remove any variation coming from stochastic lane partitioning. Independent-seed replications are handled separately as a stochastic-robustness check. \Cref{tab:sensitivity_scenarios} shows the scenario labels and parameter values used in the scenario runs. Given the roughly 14-hour runtime per configuration, a full factorial or global sensitivity design was not pursued. The three parameters examined here were chosen to cover the behavioral, computational, and structural degrees of freedom in the framework: distance decay controls the size-distance behavior imposed in Step D, assignment chunk size governs the granularity of the stochastic partitioning and the composition of downstream many-to-many blocks, and commodity diversity controls establishment specialization in Step C.

\begin{table}[!htbp]
\centering
\footnotesize
\caption{Sensitivity-analysis scenarios and parameter values.}\label{tab:sensitivity_scenarios}
\begin{tabularx}{\linewidth}{>{\raggedright\arraybackslash}p{0.49\linewidth}>{\raggedright\arraybackslash}p{0.18\linewidth}X}
\toprule
\textbf{Parameter} & \textbf{Scenario} & \textbf{Values} \\
\midrule
Distance-decay coefficients ($\beta^{\mathrm{small}},\beta^{\mathrm{large}}$) & Weak decay & 0.025; 0.0025 \\
Distance-decay coefficients ($\beta^{\mathrm{small}},\beta^{\mathrm{large}}$) & Baseline & 0.05; 0.005 \\
Distance-decay coefficients ($\beta^{\mathrm{small}},\beta^{\mathrm{large}}$) & Strong decay & 0.10; 0.01 \\
Assignment chunk size ($\Delta$) & Small chunk & 5,000 tons \\
Assignment chunk size ($\Delta$) & Baseline & 10,000 tons \\
Assignment chunk size ($\Delta$) & Large chunk & 25,000 tons \\
Initial commodity targets ($K_P^{\max},K_A^{\max}$) & Low diversity & 1 supplier; 2 receivers \\
Initial commodity targets ($K_P^{\max},K_A^{\max}$) & Baseline & 2 suppliers; 3 receivers \\
Initial commodity targets ($K_P^{\max},K_A^{\max}$) & High diversity & 4 suppliers; 6 receivers \\
\bottomrule
\end{tabularx}
\end{table}

\begin{figure*}[!tb]
    \centering
    \begin{subfigure}[t]{0.32\textwidth}
        \centering
        \includegraphics[width=\textwidth]{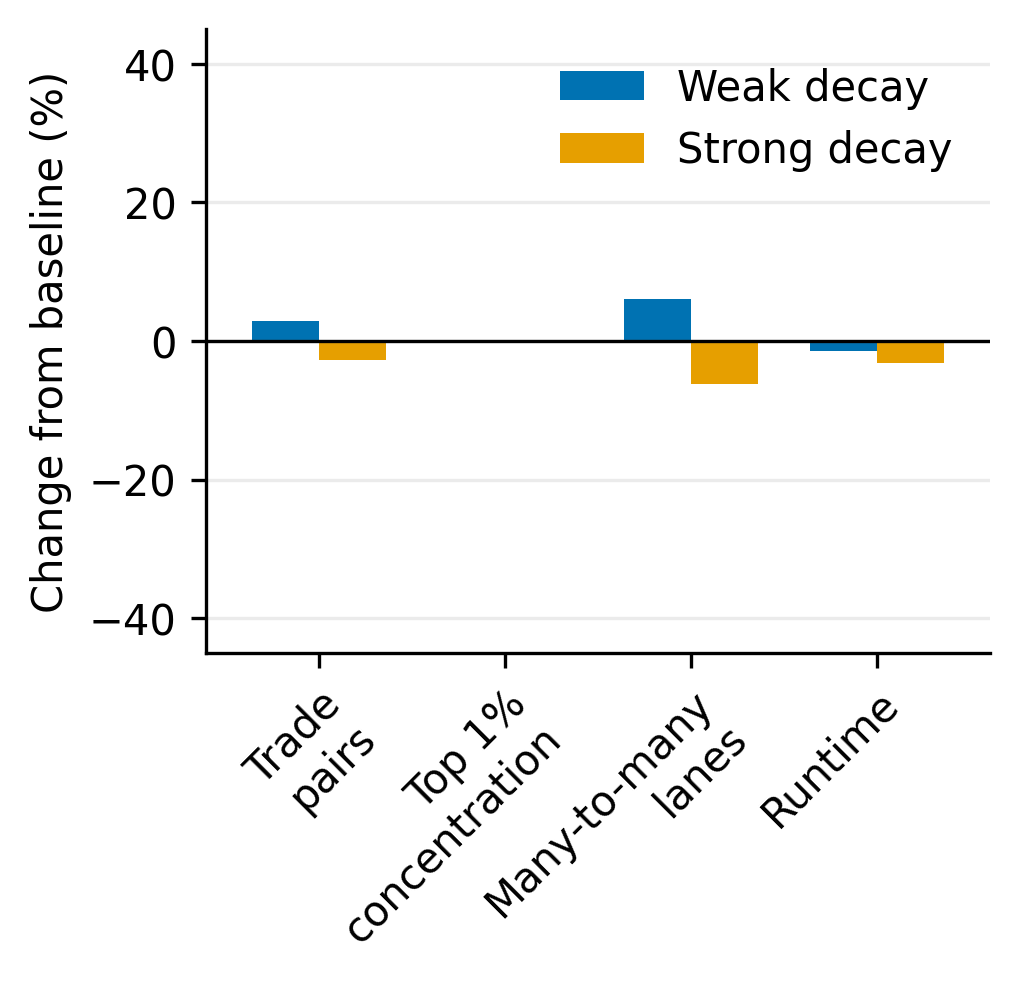}
        \caption{Distance-decay coefficients}
        \label{fig:sensitivity_changes_decay}
    \end{subfigure}
    \hfill
    \begin{subfigure}[t]{0.32\textwidth}
        \centering
        \includegraphics[width=\textwidth]{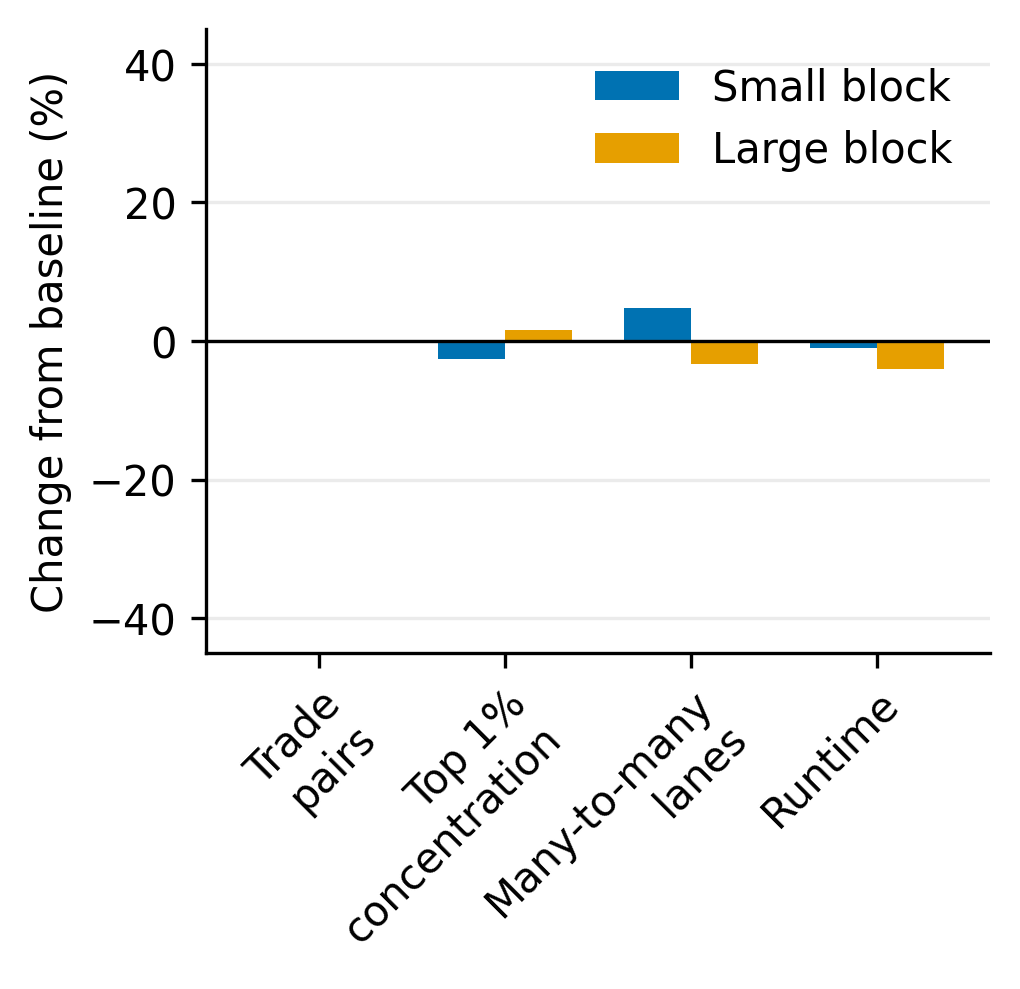}
        \caption{Assignment chunk size}
        \label{fig:sensitivity_changes_chunk}
    \end{subfigure}
    \hfill
    \begin{subfigure}[t]{0.32\textwidth}
        \centering
        \includegraphics[width=\textwidth]{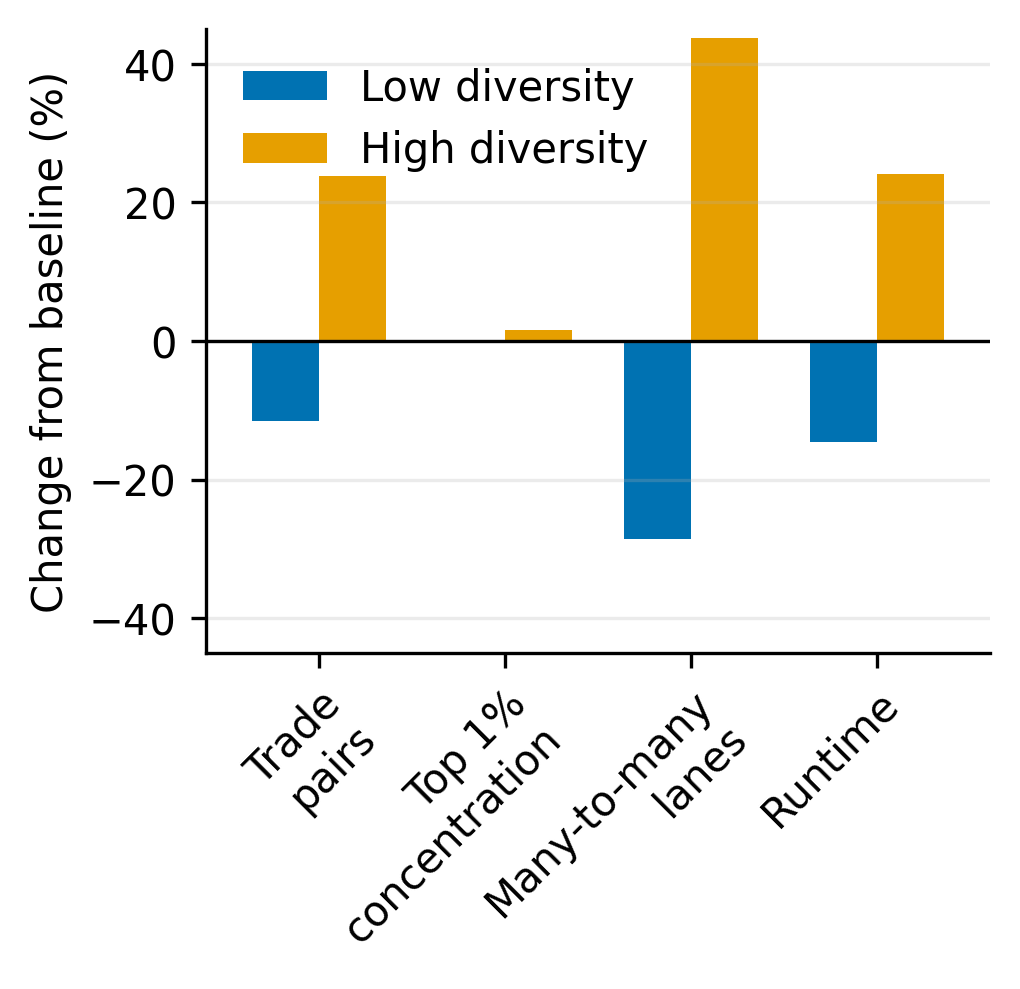}
        \caption{Commodity diversity}
        \label{fig:sensitivity_changes_diversity}
    \end{subfigure}
    \caption{Sensitivity: percentage change from the corresponding baseline setting}
    \label{fig:sensitivity_changes}
\end{figure*}

\begin{figure*}[!tb]
    \centering
    \begin{subfigure}[t]{0.47\textwidth}
        \centering
        \includegraphics[width=\textwidth]{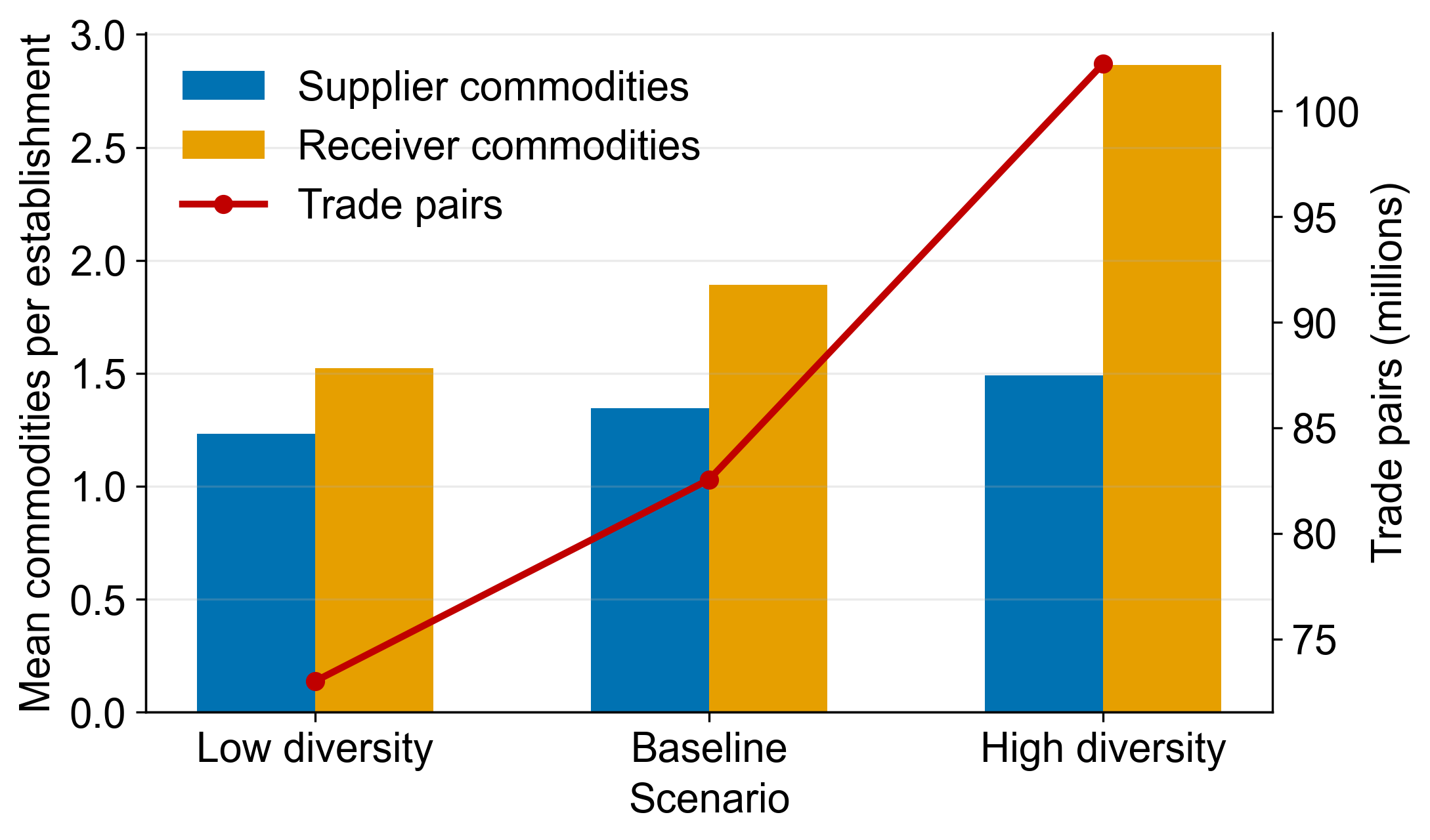}
        \caption{Realized establishment diversity and final trade pair count}
        \label{fig:sensitivity_diversity_panel}
    \end{subfigure}
    \hfill
    \begin{subfigure}[t]{0.47\textwidth}
        \centering
        \includegraphics[width=\textwidth]{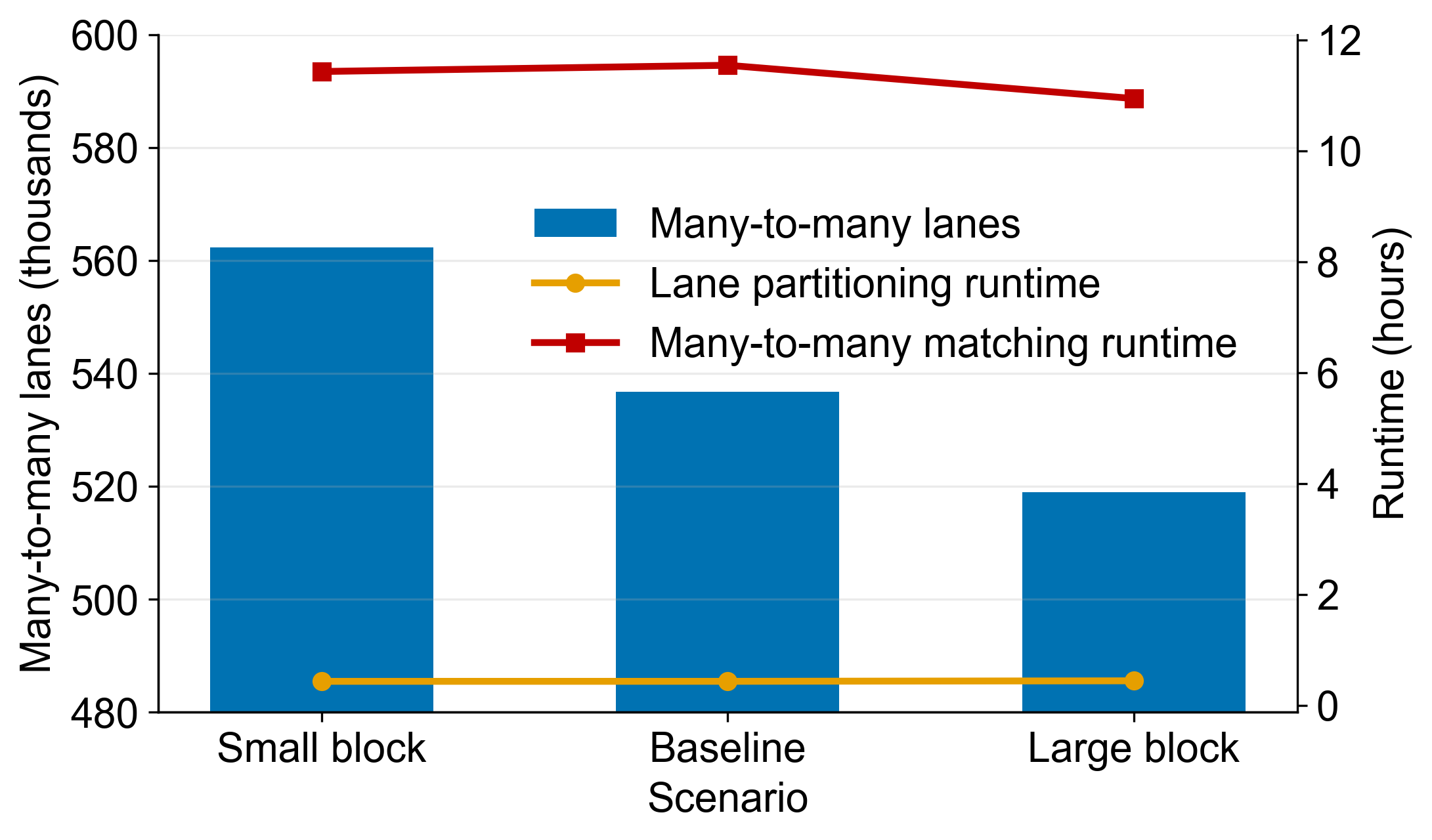}
        \caption{Many-to-many lane count and runtime by assignment chunk size}
        \label{fig:sensitivity_block_panel}
    \end{subfigure}
    \caption{Detailed sensitivity results for commodity diversity and Step D assignment chunk size.}
    \label{fig:sensitivity_detail}
\end{figure*}

Commodity diversity produced the biggest structural response (\Cref{fig:sensitivity_changes} and \cref{fig:sensitivity_diversity_panel}). Low diversity dropped final trade pairs by 11.57\%, many-to-many lanes by 28.63\%, and total runtime by 14.62\%. High diversity added 23.86\%, 43.67\%, and 24.12\% respectively. The realized mean commodity count moved from 1.35 at baseline to 1.23 for low diversity scenario and 1.49 for high diversity scenario on the supplier side, and from 1.89 to 1.52 (low diversity) and 2.86 (high diversity) on the receiver side.  The diversity setting affects both establishment specialization and the size of the downstream matching problem. A lower commodity count should not necessarily be interpreted as insufficient establishment diversity. The framework uses broad, aggregated commodity groups, each of which represents multiple specialized products. Assigning many distinct groups to a small establishment may therefore overstate its actual product scope and unnecessarily fragment its modeled flows. More restrictive diversity settings can provide a more plausible representation of smaller establishments while reducing downstream trade pair fragmentation.

Assignment chunk size mainly affected the number of many-to-many lanes and the tonnage concentration (\Cref{fig:sensitivity_changes} and \cref{fig:sensitivity_block_panel}). Dropping the chunk from 10,000 to 5,000 tons increased many-to-many lanes by 4.76\% and cut the tonnage share handled by the top 1\% of trade pairs by 2.58\%. This shows more variation on the lane assignment, allowing more suppliers/receivers to serve different lanes. Raising the chunk to 25,000 tons cut many-to-many lanes by 3.32\% and raised top-1\% concentration by 1.51\%. Total runtime was slightly lower for both alternatives, about 1\% below baseline for 5,000 tons and 4\% below for 25,000 tons.

Changing the distance-decay coefficients barely moved the aggregate distance distribution. The tonnage share within 100 miles was almost the same under weak decay, strong decay, and baseline. This is because Step A fixes the county OD flows and their distance distribution before Step D runs, so the decay coefficients only change which establishments serve which lanes, not the tons on each county pair. Stronger decay strengthened the size-distance relationship only modestly (\cref{fig:sensitivity_changes_decay}). The ton-weighted correlation between establishment-size rank and assigned distance went from 0.674 (weak) to 0.676 (baseline) to 0.677 (strong) on the supplier side, and from 0.560 to 0.576 to 0.587 on the receiver side. The locality pattern is therefore robust across the tested settings, with larger establishments shipping farther on a ton-weighted basis than smaller ones in every scenario.

Generally, aggregate tonnage controls stayed stable across all sensitivity runs, but establishment-level structure and computational requirements were more responsive. Commodity diversity was the most influential factor for the number of trade pairs, assignment chunk size drove many-to-many structure and flow concentration, and distance decay determined how existing OD lanes were split among establishments of different sizes.

\subsection{Stochastic Robustness}

Since Step D samples lanes probabilistically, ten random seeds were used to check the robustness of the assignment step. Aggregate results were very stable across the ten runs: the coefficient of variation was 0.046\% for the total number of trade pairs, 0.058\% for many-to-many lanes, 0.013\% for top-1\% tonnage concentration, 0.007\% for ton-weighted size similarity, and below 0.01\% for the average number of suppliers per receiver. The supplier and receiver size-distance correlations varied between 0.051\% and 0.065\%. Quantities outside the network structure varied more: runtime by 1.98\%, and the number of pairs exceeding the soft upper bound by 0.53\%.

Pair identity was much less stable. Only 45.1\% of the exact trade pairs appeared under all ten seeds, and among pairs above one annual ton, only 32.2\% did. This ten-way intersection is stricter than a pairwise comparison, as a relationship is counted only when it appears under every seed. Stochastic lane assignment changes many of the specific establishment connections even though scale, concentration, and size-distance behavior barely move. Individual synthetic links should not be read as deterministic predictions as discussed in the previous section, and insights should be obtained by averaging out result metrics of different seeds.

\section{Case Study Design}\label{sec:case}

The proposed national supplier selection framework enables asking questions that a zonal OD model cannot answer directly. One such question is what happens to freight movements when a share of production for a given commodity is relocated from one part of the country to another. This case study applies the framework to a controlled experiment inspired by the relocation of production capacity moving from Southern California (CA) to Texas (TX) as a reaction to nearshoring. The prospect of such a reallocation is the subject of a growing economics literature on the reorganization of global supply chains~\citep{alfaro_chor_2023_reallocation}, which motivates the experiment but does not by itself resolve where the freight consequences land inside the United States. Answering it on a subset of establishments calls for a formulation that departs from Step E in two respects, which \Cref{subsec:case_formulation} states and explains.

This paper's scope covers domestic freight only (for modeling imports and exports, see \citealp{ismael_cokyasar_2026_regional_supplier_selection}). This experiment does not model imports being substituted by U.S. production or cross-border shipments changing origin country. The focus of this study is on a domestic reallocation of existing domestic production of commodities related to top imports from Mexico. Throughout the rest of the paper, the term \textit{nearshoring case study} will be used as a proxy term to label this experiment. 

The experiment focuses on commodity groups most likely to be affected by a shift toward Mexico-oriented sourcing and production. According to the Bureau of Transportation Statistics (BTS) TransBorder Freight Annual Report~\citep{bts_transborder_2024}, the four categories of (1) computer-related machinery and parts, (2) electrical machinery and equipment and parts, (3) measuring and testing instruments, and (4) plastics and articles together accounted for about 55\% of 2024 U.S. truck imports from Mexico by value, \$334.5 billion out of a total near \$608 billion. Under our 15-group commodity aggregation, the first three of these categories fall into commodity groups 8 and 9 (metals and machinery, and electronics and precision equipment) and the fourth into commodity group 12 (plastics and miscellaneous).

The experiment is not a forecast of long-run economic geography, which would require dedicated business-relocation models, but rather a study for short term impacts given the business locations are fixed, but only their production capacities increase.

\subsection{Scenarios, Assumptions, and Motivation for a Subset Formulation}

The national supplier selection framework output is the spatial equilibrium reflected in FAF and CFS, hence, it is shaped not only by transportation costs but also by the industrial ecosystem effects, established supplier-receiver relationships, labor-market specialization, and regulatory and land-availability constraints that are hard to model in national supply chain models that do not focus on a specialized product. Any scenario analysis performed on the framework output should inherit those unobserved features. To use the framework for a nearshoring experiment while keeping this inheritance visible, we design the scenario in three steps. \Cref{tab:case_Study_params} shows the additional notations used in these steps.

\begin{table}[!htbp]
\footnotesize
\caption{Case study additional notation}\label{tab:case_Study_params}
\begin{tabularx}{\linewidth}{lX}
\toprule
\textbf{Symbol} & \textbf{Definition} \\
\midrule
$\mathcal{O}^{\mathrm{CA}},\mathcal{O}^{\mathrm{TX}}$ & Affected CA and TX supplier counties \\
$\alpha$ & Shift level: fraction of affected CA production shifted to TX, one of $\{5\%,10\%,20\%\}$ \\
$\mathcal{I}^{c,m},\mathcal{J}^{c,m}$ & Suppliers (CA-reduced + TX-augmented) and receivers (baseline CA-sourced) in the subset LP for commodity $c$, NAICS $m$ \\
$P^{c,m}_i,A^{c,m}_j$ & Subset-LP supplier capacity and receiver CA-sourced demand \\
$\bar\psi_i,\bar\psi_j$ & Within-subset normalized ranks of $P^{c,m}_i$ and $A^{c,m}_j$ \\
\bottomrule
\end{tabularx}
\end{table}

First, we specify the shift. A share $\alpha\in\{5\%,10\%,20\%\}$ of each affected CA supplier's baseline commodity $c$ production is removed and reassigned to Texas suppliers of the same NAICS. Four affected CA counties (Los Angeles, Orange, Riverside, and San Bernardino) and sixteen Texas counties covering the Dallas-Fort Worth, San Antonio, Houston, and Mexico-U.S. border metros form the affected supplier geography ($\mathcal{O}^{\mathrm{CA}}$ and $\mathcal{O}^{\mathrm{TX}}$). The CA counties represent the region around the ports of Los Angeles and Long Beach, and the TX counties represent the main border crossings regions and the major nearby industrial hubs.   Since each affected commodity has multiple producing NAICS in the CA counties, we shift within each producing NAICS separately, allocating the CA reduction among Texas establishments in the same NAICS in proportion to employment within each Texas county in that NAICS. This preserves industry identity, i.e., a facility of NAICS $m$ producing a commodity $c$ in CA is replaced by a facility of the same NAICS $m$ producing the same commodity $c$ in TX.

Second, we identify the affected trade pairs. From the baseline results, we extract all trade pairs whose supplier is in $\mathcal{O}^{\mathrm{CA}}$ for the affected commodities. These pairs identify a set of receivers $\mathcal{J}^{c,m}$ that were sourced from CA suppliers of NAICS $m$ for commodity $c$ in the baseline. Each receiver's baseline CA-sourced demand $A^{c,m}_j$ is precisely the sum of the tons it received from those suppliers (not its total consumption of commodity $c$, and not what it sources from any other origin or NAICS). This conservative interpretation is a deliberate design choice, where reallocation is restricted to the trade pairs directly implicated in the shift, and every other trade pair in the country stays exactly at its baseline value. The receiver's consumption of other commodity types is outside of the scope of this experiment. This assumption helps to focus on how the impacted customer base rearranges sourcing when CA capacity in specific producer NAICS is partially replaced by TX capacity in the same NAICS, while also keeping the national equilibrium calibrated using the baseline targets intact.

Third, we choose a formulation that aligns with the proposed framework objectives while remaining tractable. A national all-supplier-all-receiver LP for a single commodity would face the same intractability that motivated the framework's design in the first place. Step B's IO structure already selected the plausible (producer NAICS $m$, consumer NAICS $u$) pairs, and because within any producer NAICS all receivers are IO-compatible by construction, the subset problem decomposes exactly into independent (commodity, supplier NAICS) subproblems. Each subproblem is small, typically hundreds of suppliers by a few thousand receivers, and thus can be solved in minutes. 

The formulation itself reintroduces two components that Step E does not contain. Step E carries no transportation-cost term because, as noted there, every edge within an OD-commodity block shares a single county-pair distance, which leaves cost non-identifying. The subset LP is structurally different: its supplier set spans both the reduced California counties and the augmented Texas counties, so $\bar D_{ij}$ varies across edges and a cost term does separate one allocation from another. The behavioral case is equally direct. In this scenario the unobserved equilibrium constraints that Step E was matching no longer apply to the shifted trade pairs, as the affected CA suppliers reduce output and the affected TX suppliers absorb the difference regardless of the current equilibrium structure. In this setting, transportation cost minimization and the Step-D-style locality preference recover their meaning as short-run behavioral rules, and hence are included explicitly.

\subsection{Formulation}\label{subsec:case_formulation}

Fix an affected commodity $c$, a producer NAICS $m$ appearing in $\mathcal{O}^{\mathrm{CA}}$ for commodity $c$, and a shift level $\alpha$, with all subset-LP quantities below defined for that fixed level. The subset LP has:
\begin{itemize}
    \item Supplier set $\mathcal{I}^{c,m} = \mathcal{I}^{\mathrm{CA}}_{c,m} \cup \mathcal{I}^{\mathrm{TX}}_{c,m}$, where $\mathcal{I}^{\mathrm{CA}}_{c,m}$ is the CA-impacted suppliers with reduced capacity $P^{c,m}_i = (1-\alpha)\,\hat P^{c,m}_i$ (with $\hat P^{c,m}_i$ their baseline commodity $c$ tons), and $\mathcal{I}^{\mathrm{TX}}_{c,m}$ is the TX-augmented suppliers whose capacity is their baseline commodity $c$ tons plus an employment-weighted share of the total CA reduction within their Texas county.
    \item Receiver set $\mathcal{J}^{c,m}$ with fixed demand $A^{c,m}_j$ equal to receiver $j$'s baseline demand of commodity $c$ coming from CA NAICS $m$ suppliers.
    \item Edge set $\mathcal{E}^{c,m} = \mathcal{I}^{c,m} \times \mathcal{J}^{c,m}$, with all (supplier, receiver) pairs eligible. Since IO compatibility is inherited from the baseline restriction, no explicit NAICS-pair constraint is needed.
\end{itemize}

Let $x_{ij}$ be tons shipped from supplier $i$ to receiver $j$, $q_{ij}$ the soft slack on each pair upper bound $U$, and $s^{\pm}_i,r^{\pm}_j$ the shortage/excess deviation variables for supplier and receiver balance. Let $\bar D_{ij}$ denote the county-pair distance and let $\bar\psi_i,\bar\psi_j$ denote the normalized ranks of $P^{c,m}_i$ and $A^{c,m}_j$ (smallest $=0$, largest $=1$), respectively. The size-similarity score is $S_{ij}=1-|\bar\psi_i-\bar\psi_j|$, matching the definition used in Step E. The subset LP is
\begin{align}
    \min_{\mathrm{lex}} \quad & \big(\Phi^{\mathrm{sub}}_1,\;\Phi^{\mathrm{sub}}_2,\;\Phi^{\mathrm{sub}}_3\big) \label{eq:case_lex}
\end{align}
subject to
\begin{align} 
\sum_{j\in\mathcal{J}^{c,m}}x_{ij}+s^+_i-s^-_i &= P^{c,m}_i && \forall i\in\mathcal{I}^{c,m}, \label{eq:case_sup}\\ 
\sum_{i\in\mathcal{I}^{c,m}}x_{ij}+r^+_j-r^-_j &= A^{c,m}_j && \forall j\in\mathcal{J}^{c,m}, \label{eq:case_rec}\\ 
x_{ij}-q_{ij} &\le U && \forall (i,j)\in\mathcal{E}^{c,m}, \label{eq:case_ub}\\ 
x_{ij},q_{ij},s^{\pm}_{i},r^{\pm}_{j} &\ge 0. && \label{eq:case_nn} 
\end{align} 

The three objective components are 
\begin{align} 
\Phi^{\mathrm{sub}}_1 &= \sum_{i\in\mathcal{I}^{c,m}} (s^+_i+s^-_i) + \sum_{j\in\mathcal{J}^{c,m}} (r^+_j+r^-_j), \label{eq:case_phi1}\\ 
\Phi^{\mathrm{sub}}_2 &= \sum_{(i,j)\in\mathcal{E}^{c,m}} \bar D_{ij}\,x_{ij}, \label{eq:case_phi2}\\ 
\Phi^{\mathrm{sub}}_3 &= -\sum_{(i,j)\in\mathcal{E}^{c,m}}S_{ij}\,x_{ij} +\sum_{(i,j)\in\mathcal{E}^{c,m}}(1-\bar\psi_i)\,\bar D_{ij}\,x_{ij} +\sum_{(i,j)\in\mathcal{E}^{c,m}}q_{ij}. \label{eq:case_phi3} 
\end{align}

$\Phi^{\mathrm{sub}}_1$ reproduces the Step E supplier and receiver capacity balance restricted to the subset. The NAICS-pair balance is not needed because the LP is already conditional on producer NAICS $m$. $\Phi^{\mathrm{sub}}_2$ minimizes ton-miles, which stands in for transportation cost at a constant per-ton-mile rate. $\Phi^{\mathrm{sub}}_3$ combines three terms of equal priority: a negative size-similarity term that pushes larger suppliers toward larger receivers, a Step-D-style locality term that penalizes small suppliers ($\bar\psi_i$ near 0) more when they ship long distances, and the upper-bound slack.

The three-tier lexicographic ordering encodes the intended behavior. Production and consumption balance dominates because the subset must relocate the tons that CA is no longer producing without creating shortages. Transportation cost is secondary because, once balance is achieved and in the absence of other distinguishing attributes, the natural question is which suppliers reduce shipping costs. Behavioral preferences come last because they matter only among solutions that are already balanced and cost-minimal. The subset LP is implemented using Gurobi's hierarchical-objective functionality.

\subsection{Scenario Results}

The subset scenarios are solved in the order of minutes for every commodity and every scenario share.

\begin{figure*}[!htbp]
    \centering
    \begin{subfigure}[t]{0.49\textwidth}
        \centering
        \includegraphics[width=\textwidth]{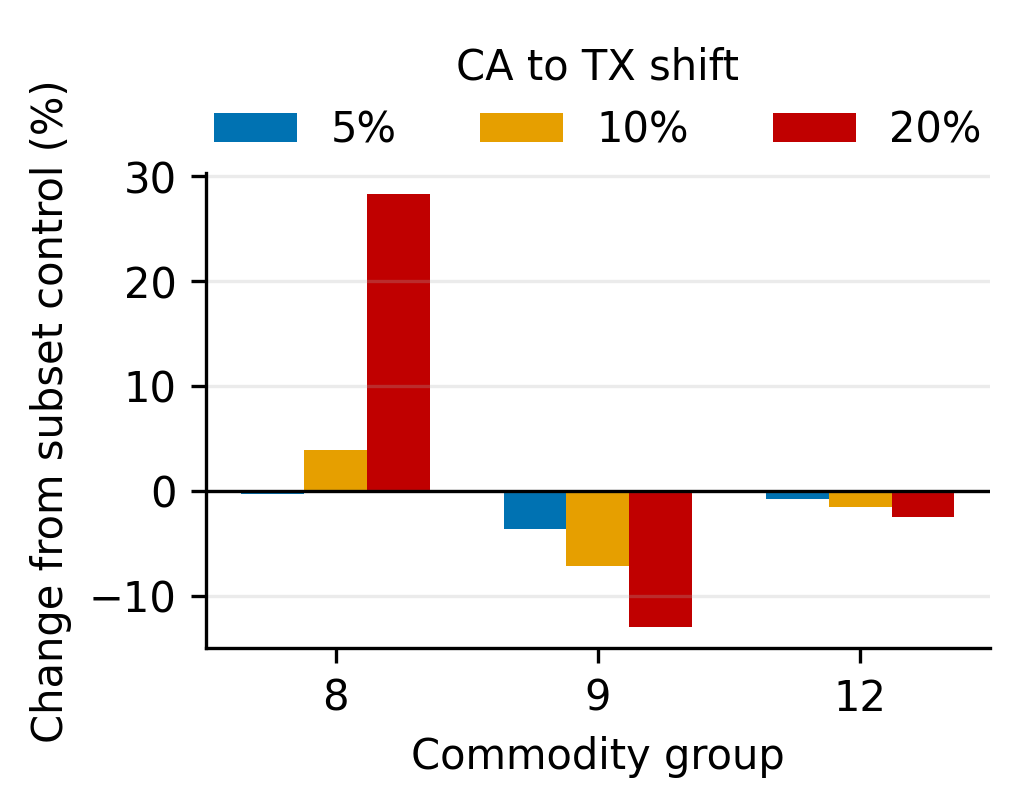}
        \caption{Relative to the $\alpha=0$ subset control}
        \label{fig:case_pct_vs_alpha0}
    \end{subfigure}
    \hfill
    \begin{subfigure}[t]{0.49\textwidth}
        \centering
        \includegraphics[width=\textwidth]{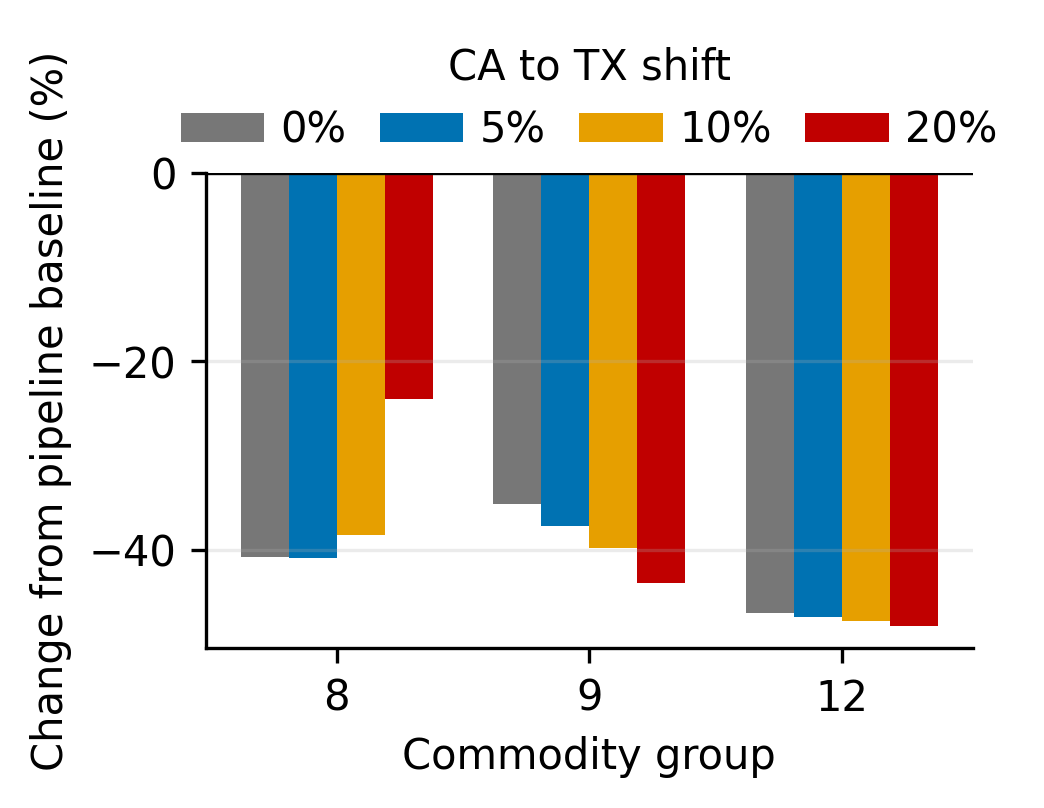}
        \caption{Relative to the pipeline baseline}
        \label{fig:case_pct_vs_pipeline}
    \end{subfigure}
    \caption{Percent change in ton-miles for the affected CA-sourced trade pairs under the subset LP scenarios.}
    \label{fig:case_ton_mile_comparison}
\end{figure*}

\Cref{tab:nearshoring_ton_miles} and \Cref{fig:case_pct_vs_alpha0} report per-commodity ton-mile change against the $\alpha=0$ subset control in millions. Commodity 9 shows monotonic and roughly linear savings across all shift levels, reaching approximately $-13\%$ at the 20\% shift. Commodity 12 shows small savings that grow modestly with the shift. However, commodity 8 shows a marginal saving at 5\%, a moderate increase at 10\%, and a large increase of approximately $+28\%$ at 20\%. 

\begin{table}[!htbp]
\centering
\footnotesize
\caption{Ton-mile change vs. the $\alpha=0$ subset control (percent)}\label{tab:nearshoring_ton_miles}
\begin{tabular}{lrrrr}
\toprule
Commodity & $\alpha=0$ ton-miles (M) & 5\% & 10\% & 20\% \\
\midrule
8 (metals \& machinery)     & 2,883 & $-0.25\%$ & $+3.90\%$ & $+28.30\%$ \\
9 (electronics \& precision) & 2,623 & $-3.60\%$ & $-7.16\%$ & $-12.91\%$ \\
12 (plastics \& misc)        & 3,726 & $-0.74\%$ & $-1.56\%$ & $-2.42\%$  \\
\bottomrule
\end{tabular}
\end{table}

\Cref{fig:case_pct_vs_pipeline} compares against the baseline result for the same three commodities. The baseline vs. $\alpha=0$ gap is large, roughly $-30\%$ to $-50\%$, and nearly identical across all shift levels. That consistency indicates the gap is dominated by the difference between the two formulations rather than by scenario content, and four differences contribute to it. The subset LP minimizes transportation cost explicitly while Step E does not, it admits every supplier-receiver pair within the subset rather than only the lanes Step D drew, it does not carry the Step B NAICS-pair balance, and it is not bound by the CFS shipping-distance calibration that Step A imposes on the pipeline. The gap therefore bounds how much shorter the affected hauls could be under a cost-minimal assignment released from those controls. It is also consistent with supplier selection reflecting industrial ecosystems and established relationships beyond transportation cost, but it does not on its own separate that explanation from the effect of the relaxations. For that reason the $\alpha=0$ versus $\alpha>0$ comparison, which holds the formulation fixed, is the one that carries the scenario findings. For scenarios with $\alpha>0$, savings increase with the shift level (except for metals and machinery), showing that greater CA capacity reduction leads to larger ton-mile reductions among affected receivers.

\subsection{Supply-Chain Geography Impacts}

\begin{figure*}[!htbp]
    \centering
    \begin{subfigure}[t]{0.49\textwidth}
        \centering
        \includegraphics[width=\textwidth]{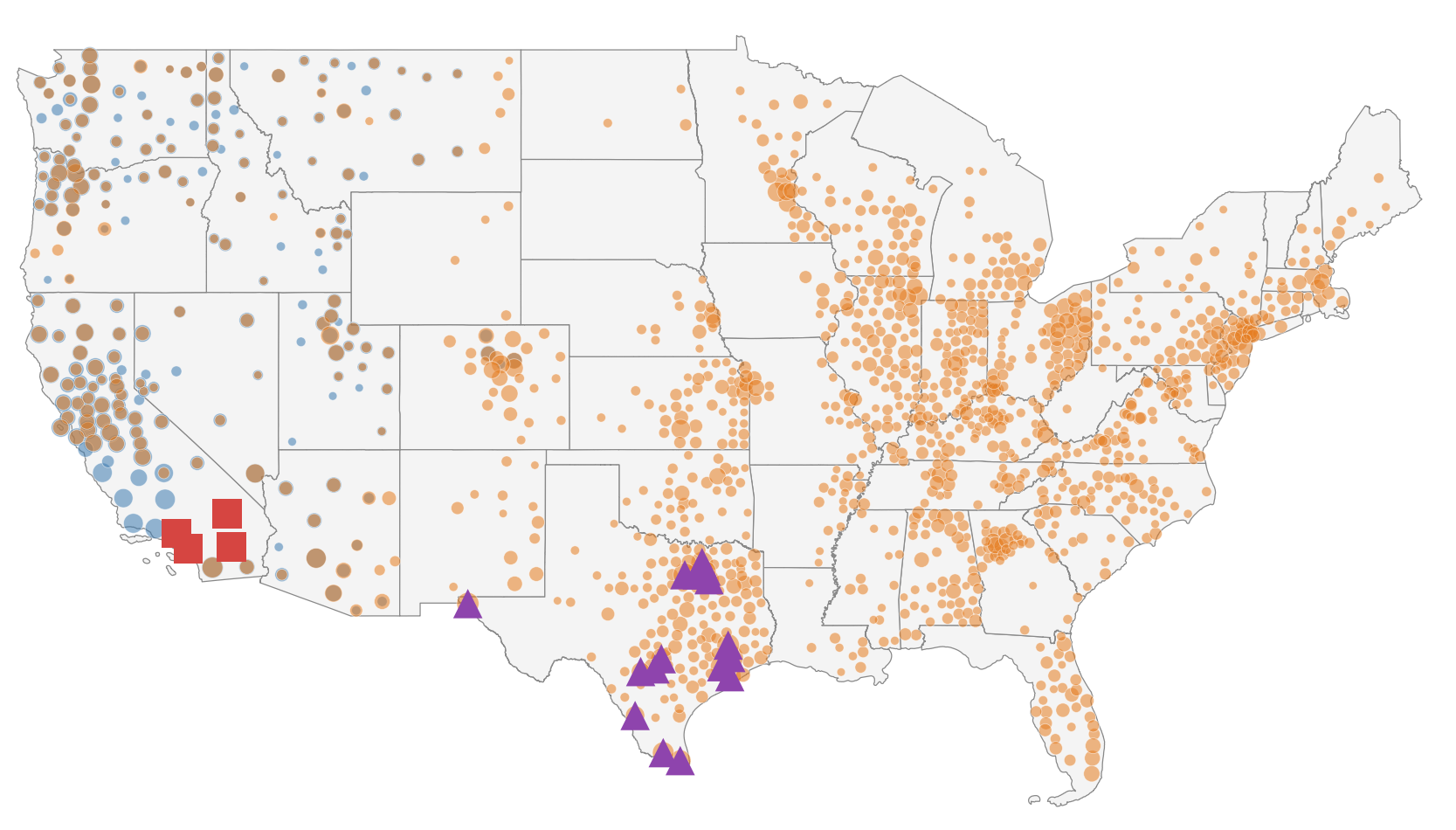}
        \caption{Commodity 8 (metals \& machinery)}
        \label{fig:case_map_c8_scenario}
    \end{subfigure}
    \hfill
    \begin{subfigure}[t]{0.49\textwidth}
        \centering
        \includegraphics[width=\textwidth]{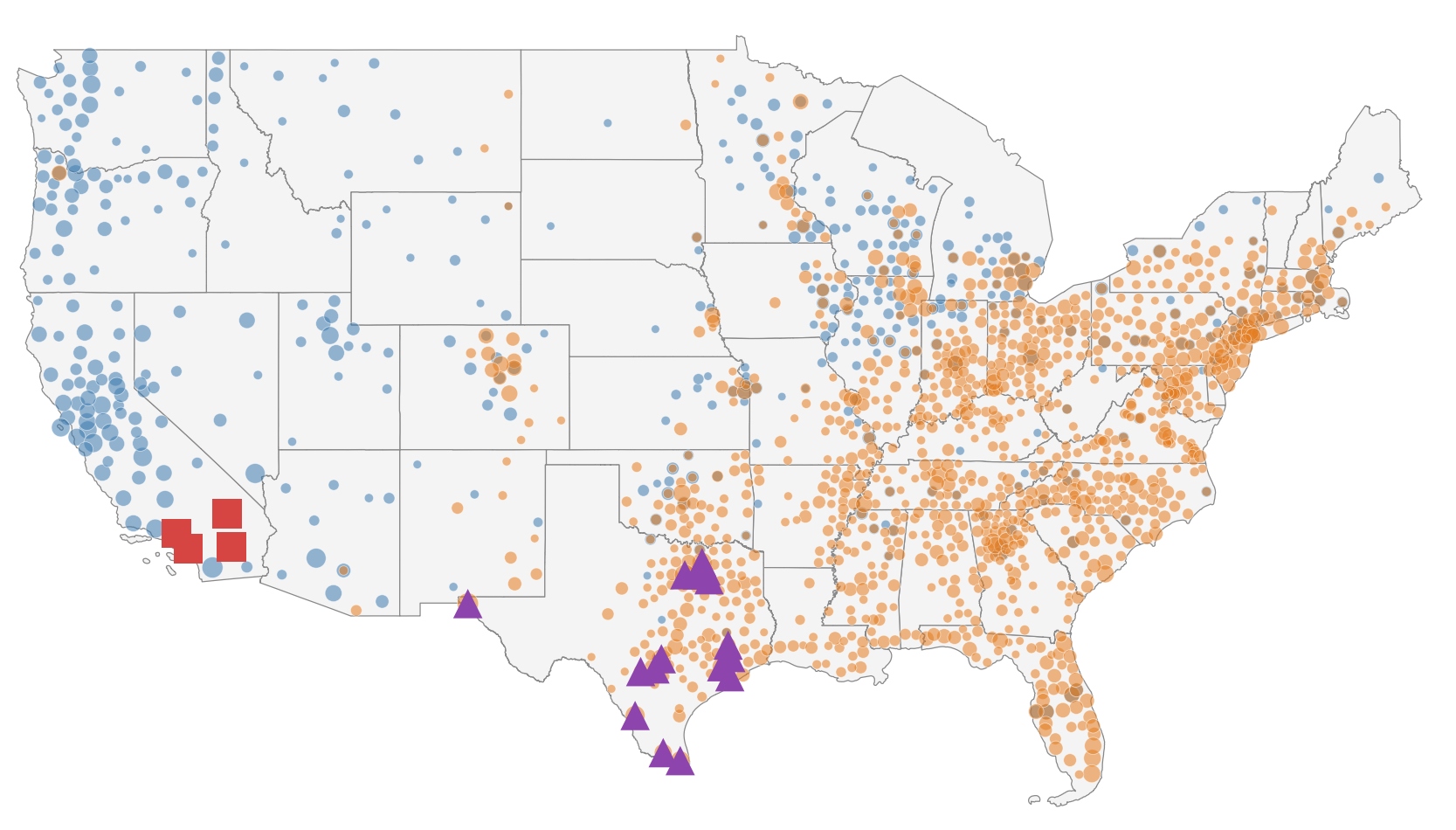}
        \caption{Commodity 9 (electronics \& precision)}
        \label{fig:case_map_c9_scenario}
    \end{subfigure}

    \vspace{3pt}
    \includegraphics[width=0.55\textwidth]{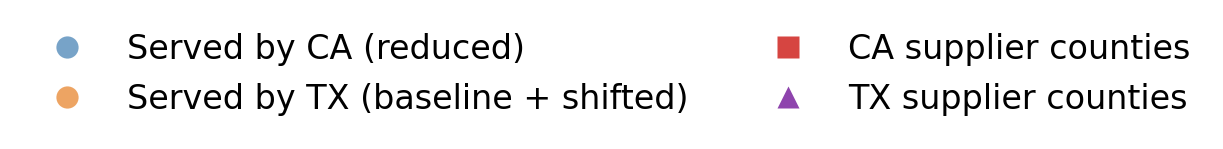}
    \caption{Destinations of the affected CA-sourced trade pairs under the $\alpha=0.20$ scenario, split by supplier origin.}
    \label{fig:case_maps}
\end{figure*}

The direction of the ton-mile response is not a property of the shift itself but of where CA's outbound trade was going in the $\alpha=0$ subset control. \Cref{fig:case_maps} maps, for two of the three case-study commodities, the destinations of the affected CA-sourced trade pairs under the 20\% shift, split by whether they are served by the reduced CA suppliers or by TX suppliers.

For commodity 8 (\cref{fig:case_map_c8_scenario}), the $\alpha=0$ CA-sourced tonnage is heavily concentrated in and around the Los Angeles basin, where 71.2\% of CA-sourced tons are delivered within 100 miles of the CA suppliers, and 89.5\% within 400 miles. This is a locally served supply chain, dominated by parts and components moving to Los Angeles (LA) basin assemblers, packagers, and manufacturers. Under the 20\% shift, the reduced CA suppliers largely keep their nearby LA-basin receivers and give up their longer-haul customers. Of the roughly 1.2 million CA-sourced tons that TX suppliers take over, about 35\% go to receivers elsewhere in California, previously supplied from an average of about 210 miles and now from about 1,130 miles, and about 46\% go to other western states, previously about 570 miles and now about 1,000 miles. These two groups account for roughly three-quarters of the ton-mile increase, since Texas is farther than California from all of them.

For commodity 9 (\cref{fig:case_map_c9_scenario}), the $\alpha=0$ CA-sourced tonnage is much more dispersed. Only 54.9\% of CA-sourced tons stay within 100 miles, and 9.8\% travel more than 1,500 miles, spread across the Midwest and East Coast. This is a nationally served supply chain, and for many of its destinations Texas is geographically closer than California. Nearly two-thirds of the CA-sourced tons displaced by the 20\% shift were going to receivers outside the western states over an average of about 2,000 miles, and TX suppliers serve them from about 950 miles, which shortens those long-haul shipments.

Commodity 12 sits between these two patterns and is not shown as a separate map. Its share within 100 miles, 70.2\%, is almost identical to commodity 8's 71.2\%, yet the two move in opposite directions. The reason is that only a small share of tonnage is reassigned, and the direction depends on where that tonnage was going rather than on the full distribution. Commodity 12's change is small and negative, so the reassigned tons were going to distant receivers, as in commodity 9, rather than to nearby ones, as in commodity 8. The change is small, about one-fifth of commodity 9's, because the rest of commodity 12's tonnage is local and stays in place.

\subsection{Scope and Interpretation of Results}

The results provide a coherent short-term picture within design boundaries that reflect the tradeoff between analytical tractability and scope.

First, the subset includes only receivers already sourced from CA in the baseline, excluding any new customers TX suppliers might capture. This bounds the analysis to substitution within existing customer bases rather than market expansion. However, this boundary isolates the supply-chain geography impacts of how shifting supply within the same customer network reshapes ton-miles before long-term supply-chain reconfiguration occurs. This isolation is valuable because it measures the geographic impacts separate from induced-demand responses.

Second, only the directly affected trade pairs are re-optimized, but other CA and out-of-region suppliers hold their baseline allocations. This rules out second-order equilibrium adjustments (e.g., an Ohio plant reducing output when a nearer TX competitor emerges). However, this constraint isolates the geographic-substitution effect from broader market competition. As both the $\alpha=0$ scenario and each shift scenario ($\alpha>0$) use identical re-optimization constraints, scenario deltas therefore reflect the supply reallocation, unbiased by changes in unaffected suppliers' behavior.

Within these boundaries, the finding is that the transportation-cost consequence of production relocation is not fixed. It depends on the baseline geographic structure of each supply chain and is strongly commodity-specific.
\section{Discussion, Conclusions, and Future Work}\label{sec:discussion}

This paper developed a national supplier selection framework that converts aggregate freight controls into establishment-level trade relationships for freight agent-based simulation, replacing an intractable unified model (1.240 trillion candidate flow variables even after spatial, industry, and commodity restrictions) with a five-stage framework. The national application produced 82.6 million trade pairs carrying 12.76 billion annual tons in 14.4 hours, with about 0.15\% of many-to-many target tonnage unresolved, establishment capacities enforced as hard upper bounds, and Step C deviations from the Step B group targets below 0.0032\% of assigned tonnage. Commodity diversity had the largest effect on trade pair count and runtime, assignment chunk size shaped many-to-many structure and concentration, and distance decay changed establishment market reach without materially changing the aggregate distance distribution that Step A had already fixed.

In the nearshoring case study, a per-(commodity, supplier NAICS) subset LP shifted 5\%, 10\%, and 20\% of manufacturing production from Southern California to Texas, and the ton-mile response differed across the three commodities. Electronics and precision instruments saved ton-miles monotonically, reaching about $-13\%$ at the 20\% level. Plastics and miscellaneous manufactured goods saved less (about $-2.4\%$). Metals and machinery went the other way, from a marginal saving at 5\% to a $+28\%$ increase at 20\%.

Three broader insights follow. First, frameworks such as this one calibrate against observed aggregate structure, which encodes not only transportation cost but also ecosystem effects, established supplier-buyer relationships, labor-market specialization, and behavioral constraints that no public dataset makes observable. The transportation-cost-only reference (the $\alpha=0$ subset re-solve) records about 30-50\% fewer ton-miles than the pipeline for the affected trade pairs, which is consistent with that effect, although the same comparison also releases several of the pipeline's controls (\Cref{sec:case}).

Second, the transportation consequences of nearshoring depend on where each commodity's current customer base sits relative to the origin and destination regions of the shift. Nationally served supply chains (electronics here) tend to benefit because Texas is closer than California to eastern destinations, whereas regionally served ones (metals and machinery in Southern California) are penalized, since the reduced California suppliers keep their nearby customers and Texas picks up the rest, which sit much closer to California. Aggregating across commodities can hide both effects. Disaggregating by commodity, and by producer NAICS within a commodity, indicates which industries are better candidates for policy-encouraged relocation of production capacity and which would be disrupted by it.

Third, aggregate and distributional network statistics (network size, flow concentration, size similarity, and the size-distance relationship) are highly stable across seeds, with coefficients of variation below 0.07\%, but only 45.1\% of exact pair relationships appear in all ten seeds. Downstream uses that depend on the identity of a specific trade pair, such as corridor-specific routing, analysis of a specific supplier, or firm-level exposure calculations, should therefore average over multiple seeds.

The resulting network should be read as a feasible synthetic realization consistent with the available controls, not as a uniquely identified or observed firm-to-firm network. Its fragmentation across 4-digit NAICS sectors, commodity groups, and BEA-derived industry pairs reflects the resolution of public freight data rather than observed supply chains. Direct external validation is not currently possible for the data reasons given in \Cref{sec:data}, so the evidence reported here is calibration and internal consistency. A realization satisfying these controls is not thereby unique, but it is consistent with what can be observed.

Further limitations remain: (1) Fragmentation could be reduced by lowering commodity diversity, and reducing assignment chunk size would prevent excessive trade concentration. (2) The CFS distance distribution cannot be reproduced exactly at the county level because it enters the model as a calibration target rather than as a fixed margin. The calibration is also national and may not hold at the regional scale, and FAF includes imports and petroleum products that the domestic CFS target excludes. (3) Intermediaries in the distribution tier are not modeled explicitly, although their NAICS sectors are included, developing downstream distribution-channel choice models can address this. (4) The case-study results are short-term impacts only, with the boundaries of the subset formulation and the reasoning behind them given in \Cref{sec:case}. Relocation models are needed to study long term impacts in tandem with this framework.

Future work will take three directions. First, converting the trade pairs into shipments and vehicle tours and routing them through a network assignment model would give the framework an external anchor without firm-level data, enabling comparison against state-level truck vehicle-miles traveled, roadway freight counts, corridor volumes, and tour characteristics. These comparisons cannot verify individual trade pairs but can test whether the network produces credible transportation outcomes. Second, the subset-LP infrastructure could model a broader family of shocks, including port outages, warehousing-geography changes tied to e-commerce growth, and industrial-policy capacity shifts, and extending the subset receiver set to adjacent-region customers would quantify the induced demand. Third, stochastic supplier-level unit values per commodity drawn from FAF distributions would capture price variation among suppliers of the same industry which would realistically represent that suppliers also differ in their product values and quality.

\section*{Acknowledgments}
This material is based on work supported by the U.S. Department of Energy (DOE), Office of Science, under contract number DE-AC02-06CH11357. This report and the work described were sponsored by the DOE Transportation Technologies Office (TTO) under the Integrated Transportation and Energy Cross-Sectoral System of Systems at Scale (ITES4), an initiative of the Energy Efficient Mobility Systems (EEMS) Program. Melissa Rossi, a DOE Office of Critical Minerals and Energy Innovation (CMEI) manager, played an important role in establishing the project concept, advancing implementation, and providing guidance.

\section*{Declaration of generative AI and AI-assisted technologies in the manuscript preparation process}
During the preparation of this work the authors used Claude (Anthropic) in order to edit language, assist with coding, and support the literature review. After using this tool, the authors reviewed and edited the content as needed and take full responsibility for the content of the published article.

\newpage
\bibliographystyle{elsarticle-harv}
\bibliography{national_supplier_selection}

\end{document}